\documentclass[10pt]{amsart}

\usepackage{graphicx}
\usepackage[foot]{amsaddr}
\usepackage{todonotes}

\usepackage{amsmath}
\usepackage{amsthm, amssymb}
\usepackage{standalone}
\usepackage[LGR,T1]{fontenc}
\usepackage[greek,english]{babel}
\languageattribute{greek}{polutoniko} 
\graphicspath{{figures/}}         
\usepackage{todonotes}

\makeatletter
    
    \@addtoreset{equation}{section}
  \makeatother

\newtheorem{thm}{Theorem}[section]

\newtheorem{prop}[thm]{Proposition}
\newtheorem{lem}[thm]{Lemma}
\theoremstyle{definition}
\newtheorem{defi}[thm]{Definition}
\newtheorem{rmk}[thm]{Remark}

\newtheorem{question}[thm]{Question}
\newtheorem{conj}[thm]{Conjecture}

\newtheorem*{notation*}{Notation}

\newcommand{\Z}{\mathbb Z}

\newcommand{\R}{\mathbb R}
\newcommand{\Q}{\mathbb Q}
\newcommand{\mcg}{\mathrm{MCG}(S)} 
\newcommand{\dil}{\mathrm{dil}}

\newcommand{\HH}{\mathbb{H}} 
\newcommand{\T}{\mathcal{T}(S)}
\newcommand{\To}{\mathcal{T}_{1,1}}
\newcommand{\QD}{\mathrm{QD}} 
\newcommand{\Vol}{\mathrm{vol}}  

\newcommand{\dt}{d_{\mathcal{T}}} 

\newcommand{\core}{\mathrm{core}}

\newcommand{\Bers}{\mathrm{Bers}} 
\newcommand{\Belt}{\mathrm{Belt}}
\usepackage[utf8]{inputenc}
\usepackage{algorithm}
\usepackage{algpseudocode}

\usepackage{hyperref}
\title[Numerical analysis via renormalized volume]{Numerical analysis on one-dimensional Teichm\"uller spaces via renormalized volume}
\author{Hidetoshi Masai}
\address{Humanities and Sciences/Museum Careers, Musashino Art University, Bldg. 12, 1-736 Ogawa-cho, Kodaira-shi, Tokyo 187-8505}
\email{hmasai@musabi.ac.jp}
\thanks{The work of the first author was partially supported by JSPS KAKENHI Grant Number 23K03085.}

\author{Ryo Matsuda}
\address{Ritsumeikan University, Biwako-Kusatsu Campus, 1-1-1 Noji-higashi, Kusatsu, Shiga 525-8577, Japan}
\email{r-mat@fc.ritsumei.ac.jp}

\begin{document}
\begin{abstract}
We study the distance function $d_R$ on one-dimensional Teichm\"uller spaces induced by the renormalized volume of quasi-Fuchsian manifolds. 
We develop a numerical algorithm based on the method of Komori and Sugawa to compute Bers embeddings and evaluate $d_R(p, \psi(p))$ along the Teichm\"uller geodesic axis of $\psi$ for the four-punctured sphere. 
Our numerical experiments for several $3$-braid pseudo-Anosov mappings suggest that the Teichm\"uller geodesic axis is not a geodesic with respect to $d_R$ in general, although the two axes appear quite likely to coincide for highly symmetric braids such as $\sigma_1^2\sigma_2^{-2}$.
\end{abstract}
\maketitle
\tableofcontents
\section{Introduction}
The notion of renormalized volume of quasi-Fuchsian manifolds has attracted much attention as a bridge between hyperbolic geometry of 3-manifolds and Teichm\"uller theory. 
In this paper, we report on numerical experiments related to the renormalized volume.
The space of quasi-Fuchsian manifolds is parametrized by the product of two copies of the Teichm\"uller space, 
and hence the renormalized volume defines a function $V_R:\T\times\T\to\R_{\geq 0}$.
By the work of Krasnov-Schlenker \cite{KS08} and Guillarmou-Moroianu-Rochon \cite{GMR17}, 
the function $V_R$ has a variation formula in terms of the Schwarzian derivatives that define the Bers embeddings, namely
\[
V_R(X,Y) = \int_0^T-\mathrm{Re}\langle \dot{\sigma}(t), q_X(\sigma(t))\rangle dt
\]
where 
\begin{itemize}
    \item $\sigma:[0,T]\to\T$ is a piecewise differentiable path connecting $Y$ and $X$,
    \item $\dot{\sigma}(t)$ is the tangent vector of $\sigma(t)$ represented as a Beltrami differential, and
    \item $q_X(\sigma(t))$ is the holomorphic quadratic differential on $\sigma(t)$ obtained by the Bers embedding with respect to $\sigma(t)$ (see \S \ref{sec.TMB}).
\end{itemize}

However, the numerical calculation of the Bers embeddings, or equivalently the Schwarzian derivatives $q_X(\sigma(t))$, is highly non-trivial, 
and to the best of the authors' knowledge at the time of writing, there is no known numerical method to compute the Schwarzian derivatives for general surfaces.

Hence, we instead focus on the distance function $d_R:\T\times\T\to\R_{\geq 0}$ defined by Masai \cite{Mas21, Mas25} via the renormalized volume, namely
\[
d_R(X,Y) = \sup_{Z\in\T} \{V_R(X,Z) - V_R(Y,Z)\}.
\]
The distance $d_R$ also has a variation formula in terms of the Bers embedding:
\begin{equation}
d_R(X,Y) = \sup_{Z\in\T} \int_0^T-\mathrm{Re}\langle \dot{\sigma}(t), q_Z(\sigma(t))\rangle dt\label{eq:integral_formula-d}
\end{equation}
where $\sigma:[0,T]\to\T$ is a piecewise differentiable path connecting $Y$ and $X$, 
and $q_Z(\sigma(t)) \in \mathrm{Bers}_{\sigma(t)}\subset \QD_\infty(\sigma(t))$ is the holomorphic quadratic differential obtained as the Schwarzian derivative corresponding to the Bers embedding of $Z$ based at $\sigma(t)$

By the work of Komori-Sugawa \cite{KomSug04} and \cite{KSWY06}, 
we have an effective numerical method to compute and visualize the Bers embedding for the once-punctured torus and the four-punctured sphere.
Therefore, although the identification between the Bers embedding and the Teichm\"uller space is highly non-trivial to compute in general,
 we can effectively compute the supremum in \eqref{eq:integral_formula-d} for the once-punctured torus and the four-punctured sphere.

 As a comparison, let us see a variation formula for the Teichm\"uller distance $\dt:\T\times\T\to\R_{\geq 0}$:
\begin{equation}
\dt(X,Y) = \sup_{Z\in\T} \int_0^T-\mathrm{Re}\langle \dot{\sigma}(t), \phi_Z(\sigma(t))\rangle dt \label{eq:integral_formula-dt}
\end{equation}
where $\QD_1(\sigma(t))$ is the space of integrable holomorphic quadratic differentials on $\sigma(t)$, and $\phi_Z(\sigma(t))\in \QD_1(\sigma(t))$ is the holomorphic quadratic differential on $\sigma(t)$ obtained as the terminal differential of the Teichm\"uller mapping from $Z$ to $\sigma(t)$ (see Proposition \ref{prop:integral_formula-dt} and \cite{IT}).

The only difference between the two formulas \eqref{eq:integral_formula-d} and \eqref{eq:integral_formula-dt} is the domain of holomorphic quadratic differentials that we take the supremum over.
Therefore, in this paper, we focus on the following problem:
Given a pseudo-Anosov mapping $\psi$, is the Teichm\"uller geodesic axis of $\psi$ in the Teichm\"uller space a geodesic axis with respect to the distance $d_R$?

We investigate certain pseudo-Anosov mappings $\psi$ on the four-punctured sphere given as 3-braids, namely
\begin{enumerate}
    \item $\sigma_1^2\sigma_2^{-2}$
    \item $\sigma_1\sigma_2^{-1}$
    \item $\sigma_1\sigma_2^{-1}\sigma_1$
\end{enumerate}
For each of these pseudo-Anosov mappings, we compute the Teichm\"uller geodesic axis of $\psi$ in the Teichm\"uller space, which in this case is identified with the upper half-plane $\mathbb{H}$.
To compute the distance $d_R$ between two points on the axis, we need to compute the supremum in \eqref{eq:integral_formula-d}.
Computing the Beltrami differentials is not very difficult, and was already done in \cite{Mas23}.
Hence, we need to compute the Bers embeddings along the axis of $\psi$.
The computation of the Bers embedding is done by the method of Komori-Sugawa \cite{KomSug04}; in other words, we draw a large number of pleating rays.
Then when we compute the supremum in \eqref{eq:integral_formula-d}, we take the supremum over the pleating rays.
The details of the numerical method are explained in \S \ref{sec:algorithms}, and the numerical results are shown in \S \ref{sec:results}.

The computational results suggest that the Teichm\"uller geodesic axis of $\psi$ is {\em not} a geodesic with respect to the distance $d_R$ in general.
In \cite{Mas21}, it is proved that for a closed surface $S$, the stable translation length of a pseudo-Anosov mapping $\psi$ with respect to the distance $d_R$ is equal to the hyperbolic volume of the mapping torus $M_\psi$.
Assuming the same holds for punctured surfaces (Conjecture \ref{conj:VR=VC}), we should have $d_R(p, \psi(p)) \geq \mathrm{vol}(M_\psi)$ for any $p \in \T$, with equality if and only if $p$ lies on a geodesic axis of $\psi$ with respect to $d_R$.
As summarized in Table \ref{table:results}, our numerical results show that $d_R(p,\psi(p))$ is strictly greater than $\mathrm{vol}(M_\psi)$ for the braid $\sigma_1\sigma_2^{-1}\sigma_1$, 
while for the highly symmetric braid $\sigma_1^2\sigma_2^{-2}$, $d_R(p,\psi(p))$ coincides with $\mathrm{vol}(M_\psi)$ within numerical precision and the supremum is attained in the direction of the stable lamination.
This suggests that the Teichm\"uller geodesic axis of $\psi$ fails to be a $d_R$-geodesic in general, although the two axes may coincide in special symmetric cases.

The paper is organized as follows.
In \S \ref{sec:preliminaries}, we recall the necessary background on Teichm\"uller spaces, Bers embeddings, and renormalized volume. 
In \S \ref{sec:distance}, we study the distance \(d_R\) on one-dimensional Teichm\"uller spaces. 
Section \ref{sec:strategy} explains the relationship between our numerical experiments and the hyperbolic volumes of mapping tori.
In \S \ref{sec:numerical_computation} and \S \ref{sec:algorithms}, we describe the theoretical background and numerical algorithms for computing Bers embeddings and the distance \(d_R\). 
Finally, we discuss the geometric questions motivating our computations in \S \ref{sec:conjectures} and present the numerical results in \S \ref{sec:results}.

\section{Preliminaries} \label{sec:preliminaries}

\subsection{Teichm\"uller space, the mapping class group, and the Bers embedding}\label{sec.TMB}

Let $S$ be a fixed topological surface of finite type, which in our setting is typically the once-punctured torus $S_{1,1}$ or the four-punctured sphere $S_{0,4}$. A marked Riemann surface is a pair $(X, f)$ consisting of a Riemann surface $X$ and an orientation-preserving homeomorphism $f \colon S \to X$. 
The Teichm\"uller space $\T$ is defined as the space of equivalence classes $[X, f]$ of such marked surfaces. 
Here, two markings $(X_1, f_1)$ and $(X_2, f_2)$ are considered equivalent if the map $f_2 \circ f_1^{-1} \colon X_1 \to X_2$ is isotopic to a biholomorphic mapping. 
We often drop the marking from the notation and simply refer to $X \in \T$ when the marking is understood from the context.

The mapping class group $\mcg$ is defined as the group of isotopy classes of orientation-preserving homeomorphisms of $S$.
$\mcg$ acts naturally on $\T$ by pre-composition to the markings. 
Namely, the action of an element $[\psi] \in \mcg$ represented by a homeomorphism $\psi \colon S \to S$ is given by $[\psi] \cdot [X, f] = [X, f \circ \psi^{-1}]$. 
Of particular interest to us is the action induced by a pseudo-Anosov homeomorphism. 

To study the analytical structure of the Teichm\"uller space, we fix a base marked Riemann surface $X_0 = \mathbb{H} / \Gamma \in \T$, where $\Gamma \subset \mathrm{PSL}(2, \mathbb{R})$ is a Fuchsian group uniformizing $X_0$. 
Let $L^\infty(X_0)$ denote the Banach space of essentially bounded
Beltrami differentials on $X_0$, and let $\Belt(\mathbb{H},\Gamma)$
denote the open unit ball in the Banach space of essentially bounded
$\Gamma$-invariant Beltrami differentials on $\mathbb{H}$.
By the measurable Riemann mapping theorem, for each $\tilde{\mu} \in \Belt(\mathbb{H}, \Gamma)$, there exists a unique quasiconformal homeomorphism $w^\mu \colon \mathbb{H} \to \mathbb{H}$ fixing $0, 1$, and $\infty$ that solves the Beltrami equation $\bar{\partial} w = \tilde{\mu} \partial w$. 
We say two coefficients $\tilde{\mu}, \tilde{\nu} \in \Belt(\mathbb{H}, \Gamma)$ are equivalent, denoted by $\tilde{\mu} \sim \tilde{\nu}$, if their corresponding solutions coincide on the boundary, i.e., $w^\mu|_{\partial \mathbb{H}} = w^\nu|_{\partial \mathbb{H}}$. 
The Teichm\"uller space based at $X_0$ can thus be analytically identified with the quotient space $\T \cong \Belt(\mathbb{H}, \Gamma) /\!\sim$. 

Infinitesimally, the tangent space $T_{X_0} \T$ is naturally identified with the space of Beltrami differentials modulo infinitesimally trivial deformations. 
A Beltrami differential $\mu \in L^\infty(X_0)$ is called infinitesimally trivial if it pairs to zero with any integrable holomorphic quadratic differential $q \in \QD_1(X_0)$. We denote the closed subspace of such trivial deformations by $N(X_0)$, which is explicitly defined as
\[
N(X_0) := \left\{ \mu \in L^\infty(X_0) \ \middle| \ \int_{X_0} q(z) \mu(z) \, |dz|^2 = 0 \text{ for all } q \in \QD_1(X_0) \right\}.
\]
With this notation, we obtain the concrete identification of the tangent space as the quotient space $T_{X_0} \T \cong L^\infty(X_0) / N(X_0)$. 

The cotangent space $T_{X_0}^* \T$ is identified with the Banach space $\QD_1(X_0)$ equipped with the $L^1$-norm. The duality is given by the natural pairing
\[
\langle q, \mu \rangle = \int_{X_0} q(z) \mu(z) \, |dz|^2
\]
between $q \in \QD_1(X_0)$ and a tangent vector $[\mu] \in T_{X_0} \T$. This specific duality between the $L^1$-norm on quadratic differentials and the quotient $L^\infty$-norm on Beltrami differentials induces the Teichm\"uller distance on $\T$.
Let $\dt:\T\times\T\to\R_{\geq 0}$ denote the Teichm\"uller distance between two points in $\T$.
For comparison with the renormalized volume distance, we derive an integral formula for the Teichm\"uller distance from its classical first variation formula.
\begin{prop}\label{prop:integral_formula-dt}
Let $X,Y\in\T$, and let $\sigma:[0,T]\to\T$ be a piecewise
$C^1$ path with $\sigma(0)=Y$ and $\sigma(T)=X$.
For $Z,W\in\T$ with $Z\ne W$, let
$\phi_Z(W)\in\QD_1(W)$ denote the terminal quadratic differential
of the Teichm\"uller mapping from $Z$ to $W$, normalized by
$\|\phi_Z(W)\|_1=1$, and set $\phi_Z(Z)=0$.
Then
\[
\dt(X,Y)
=
\sup_{Z\in\T}
\int_0^T
-\mathrm{Re}\langle\dot{\sigma}(t),
\phi_Z(\sigma(t))\rangle\,dt.
\]
\end{prop}
\begin{proof}
Fix $Z\in\T$. The first variation formula for the
Teichm\"uller distance (see, e.g., \cite{IT}) gives
\[
\frac{d}{dt}\dt(Z,\sigma(t))
=
\mathrm{Re}\langle\phi_Z(\sigma(t)),\dot{\sigma}(t)\rangle
\]
whenever $\sigma$ is differentiable and $\sigma(t)\ne Z$.
By integration, we obtain
\[
\int_0^T
-\mathrm{Re}\langle\phi_Z(\sigma(t)),\dot{\sigma}(t)\rangle\,dt
=
\dt(Z,Y)-\dt(Z,X).
\]
By the triangle inequality,
\[
\dt(Z,Y)-\dt(Z,X)\leq\dt(X,Y).
\]
Equality holds for $Z=X$.
Taking the supremum over $Z\in\T$ proves the assertion.
\end{proof}

The quotient representation $\T \cong \Belt(\mathbb{H}, \Gamma) /\!\!\!\sim$ also naturally leads to the Bers embedding via simultaneous uniformization. We extend $\tilde{\mu} \in \Belt(\mathbb{H}, \Gamma)$ to the Riemann sphere $\hat{\mathbb{C}}$ by setting it to zero on the lower half-plane $\mathbb{H}^*$. Let $W^\mu \colon \hat{\mathbb{C}} \to \hat{\mathbb{C}}$ be the unique quasiconformal mapping fixing $0, 1$, and $\infty$ whose Beltrami coefficient is this extended $\tilde{\mu}$. Since the Beltrami coefficient vanishes on $\mathbb{H}^*$, the restriction $W^\mu|_{\mathbb{H}^*}$ is conformal. The Schwarzian derivative of this conformal map,
\[
S(W^\mu|_{\mathbb{H}^*})(z) = \left( \frac{(W^\mu)''}{(W^\mu)'} \right)' - \frac{1}{2} \left( \frac{(W^\mu)''}{(W^\mu)'} \right)^2,
\]
is a holomorphic function on $\mathbb{H}^*$ that satisfies the transformation rule of a quadratic differential under $\Gamma$. This induces a holomorphic quadratic differential $q(z)dz^2$, where $X_0^* = \mathbb{H}^* / \Gamma$ is the mirror image of $X_0$. The mapping that assigns the equivalence class $[\tilde{\mu}]$ to the Schwarzian derivative $S(W^\mu|_{\mathbb{H}^*})$ is called the Bers embedding. 

The target space $\QD_\infty(X_0^*)$ is a Banach space equipped with the hyperbolic $L^\infty$-norm $\| \phi \|_\infty = \sup_{z \in \mathbb{H}^*} (\mathrm{Im}\, z)^2 |\phi(z)|$. For a base point $X \in \T$, the Bers embedding realizes the Teichm\"uller space as $\Bers_X \subset \QD_\infty(X^*)$. We denote the image of any marked surface $Y \in \T$ under this embedding by $q_Y(X) \in \Bers_X$.

The Bers embedding defines a well-defined, injective, and holomorphic map from $\T$ into $\QD_\infty(X_0^*)$. Furthermore, by the Ahlfors--Weill extension theorem and Nehari's univalence criterion, the image $\Bers_{X_0}$ contains the open ball of radius $1/2$ and is entirely contained within the open ball of radius $3/2$ around the origin.

Furthermore, the Ahlfors--Weill theorem provides an explicit continuous right inverse to the Bers projection $\Phi \colon \Belt(\mathbb{H}, \Gamma) \to \QD_\infty(X_0^*)$ defined by $\mu \mapsto S(W^\mu|_{\mathbb{H}^*})$, over this inner ball. For any holomorphic quadratic differential $\phi \in \QD_\infty(X_0^*)$ strictly within the ball of radius $1/2$ (i.e., $\|\phi\|_\infty < 1/2$), one can construct a specific Beltrami coefficient $\mu_\phi$ on $\mathbb{H}$ defined by
\[
\mu_\phi(z) = -2 (\mathrm{Im}\, z)^2 \overline{\phi(\bar{z})}, \quad z \in \mathbb{H}.
\]
By the assumption $\|\phi\|_\infty < 1/2$, it immediately follows that $|\mu_\phi(z)| < 1$, ensuring $\mu_\phi \in \Belt(\mathbb{H}, \Gamma)$. 
The unique quasiconformal mapping on $\hat{\mathbb{C}}$ whose Beltrami coefficient is $\mu_\phi$ on $\mathbb{H}$ and $0$ on $\mathbb{H}^*$ has the remarkable property that the Schwarzian derivative of its conformal restriction to $\mathbb{H}^*$ exactly coincides with $\phi$. 
The assignment $\phi \mapsto \mu_\phi$ is called the Ahlfors--Weill section. 

In this paper, we draw the Bers embeddings by using the method developed by Komori and Sugawa \cite{KomSug04}.
See \S \ref{sec:algorithms} for more discussions of how we draw the Bers embedding.

\subsection{Boundaries of Teichm\"uller space}
\label{sec:boundaries}

Recall that a measured lamination on $S$ is a geodesic lamination carrying a translation-invariant transverse measure. We shall denote the space of measured laminations by $\mathcal{ML}(S)$. The space of projective measured laminations, defined as the quotient $\mathcal{PML}(S) = (\mathcal{ML}(S) \setminus \{0\}) / \mathbb{R}_{>0}$, is obtained by scaling. 
The equivalence class of $\mu \in \mathcal{ML}(S)$ up to positive scalar multiples is denoted by $[\mu] \in \mathcal{PML}(S)$.

By the foundational work of Thurston, the Teichm\"uller space $\T$ embeds into a closed ball whose geometric boundary $\partial \T$ is homeomorphic to $\mathcal{PML}(S)$. We write $\overline{\T}^{\mathrm{Th}} = \T \cup \mathcal{PML}(S)$ to denote this Thurston compactification. 
The action of the mapping class group $\mcg$ on $\T$ extends to a continuous action by homeomorphisms on $\overline{\T}^{\mathrm{Th}}$.

Restricting our attention to the once-punctured torus $S_{1,1}$, the boundary $\mathcal{PML}(S_{1,1})$ can be canonically identified with the extended real line $\hat{\mathbb{R}} = \mathbb{R} \cup \{\infty\}$, viewed as the circle at infinity $\partial_\infty \mathbb{H}$ of the Farey tessellation. Via this correspondence, the set of rational numbers $\hat{\mathbb{Q}}$ represents the simple closed curves, and the irrational numbers correspond to the uniquely ergodic laminations on $S_{1,1}$. By a theorem of Minsky \cite{Min99}, the Thurston boundary is topologically equivalent to the Bers boundary in the case of the once-punctured torus, which links the geometric and analytic compactifications.

A mapping class $\psi \in \mcg$ is said to be a \emph{pseudo-Anosov map} if there is a real number $\dil(\psi) > 1$, known as the dilatation, and a pair of measured laminations $\Lambda_+, \Lambda_- \in \mathcal{ML}(S)$, representing the stable and unstable laminations, satisfying
\[
\psi(\Lambda_+) = \dil(\psi) \cdot \Lambda_+ \quad \text{and} \quad \psi(\Lambda_-) = \dil(\psi)^{-1} \cdot \Lambda_-.
\]
Since the laminations $\Lambda_\pm$ are uniquely ergodic, their projective classes $[\Lambda_+]$ and $[\Lambda_-]$ are identified with quadratic irrationals in $\hat{\mathbb{R}} = \partial_\infty \mathbb{H}$. 

The behavior of pseudo-Anosov maps on the Thurston compactification is completely characterized by the following well-known dynamical property, which is essential for our investigation of asymptotic limits.

\begin{lem}[North-south dynamics] \label{lem.NSdym}
Let $\psi \in \mcg$ be a pseudo-Anosov map with stable and unstable projective measured laminations $[\Lambda_+]$ and $[\Lambda_-]$. The extended continuous action of $\psi$ on the Thurston compactification $\overline{\T}^{\mathrm{Th}}$ exhibits north-south dynamics. Namely, $[\Lambda_+]$ and $[\Lambda_-]$ are the unique fixed points of $\psi$ on $\overline{\T}^{\mathrm{Th}}$, and for any compact set $K \subset \overline{\T}^{\mathrm{Th}} \setminus \{[\Lambda_-]\}$ and any open neighborhood $U$ of $[\Lambda_+]$, there exists an integer $N > 0$ such that $\psi^n(K) \subset U$ for all $n \geq N$.
\end{lem}

In the specific case of the once-punctured torus $S_{1,1}$, this dynamical property implies that the sequence of iterations $\psi^n(X)$ for any base surface $X \in \T$ converges to $[\Lambda_+]$ in the Thurston compactification as $n \to \infty$. 

\subsection{Quasifuchsian manifolds, convex cores, and renormalized volume}
\label{sec:quasifuchsian_renormalized}

By the simultaneous uniformization theorem of Bers, for any ordered pair of
points $X,Y\in\T$, there exists a unique quasifuchsian group
\[
    Q(X,Y)\subset \mathrm{PSL}(2,\mathbb{C}),
\]
up to conjugation. Its domain of discontinuity on the Riemann sphere
$\widehat{\mathbb{C}}$ has two simply connected invariant components,
$\Omega^+$ and $\Omega^-$, such that the quotients
\[
    \Omega^+/Q(X,Y)
    \quad\text{and}\quad
    \Omega^-/Q(X,Y)
\]
are conformally equivalent to $X$ and $\overline{Y}$, respectively. The
corresponding quasifuchsian $3$-manifold
\[
    M(X,Y)=\mathbb{H}^3/Q(X,Y)
\]
is homeomorphic to $S\times\mathbb{R}$.

The \emph{convex core} of $M(X,Y)$, denoted by
\[
    \core(Q(X,Y)),
\]
is the minimal non-empty closed convex submanifold containing all closed
geodesics. Since the quasifuchsian manifold $M(X,Y)$ has infinite hyperbolic
volume, the convex core volume
\[
    \Vol(\core(Q(X,Y)))
\]
serves as a canonical finite-volume substitute. 

We now recall the relation between convex core volumes and mapping tori. Let
$\psi:S\to S$ be a pseudo-Anosov map. Its mapping torus is defined by
\[
    M_\psi
    :=
    S\times[0,1]/(x,1)\sim(\psi(x),0).
\]
By Thurston's hyperbolization theorem, $M_\psi$ admits a complete hyperbolic
metric of finite volume.

For a fixed point $X\in\T$, we consider the sequence of quasifuchsian manifolds
\[
    Q_n
    :=
    Q(\psi^{-n}(X),\psi^n(X)).
\]
The following asymptotic formula relates the convex core volume of $Q_n$ to
the hyperbolic volume of the mapping torus $M_\psi$.

\begin{thm}[Asymptotics of convex core volumes]
\label{thm:Kojima-McShane}
Let $S$ be either a closed orientable surface of genus $g>1$, a once-punctured
torus, or a four-punctured sphere. Let $\psi:S\to S$ be a pseudo-Anosov map.
Then
\[
    \left|
    \Vol(\core(Q_n))
    -
    2n\Vol(M_\psi)
    \right|
    =
    O(1)
    \qquad
    (n\to\infty).
\]
\end{thm}

For closed surfaces, this asymptotic relationship was established by
Kojima--McShane \cite{KM18,BB16}. The corresponding statement for the
once-punctured torus and the four-punctured sphere was proved in
\cite{MM_core}.

Although the convex core volume is continuous with respect to the
Teichm\"uller metric, it is not smooth. 
The lack of smoothness comes from changes in the bending data of the boundary of the convex core. 
To perform smooth calculus on Teichm\"uller space, one instead considers another
finite geometric invariant: the \emph{renormalized volume}, studied by
Krasnov--Schlenker \cite{KS08} for closed surfaces and formulated for
finite-type surfaces with punctures by Guillarmou--Moroianu--Rochon \cite{GMR17}.

The renormalized volume defines a smooth function
\[
    V_R:\T\times\T\longrightarrow\mathbb{R},
\]
where $V_R(X,Y)$ denotes the renormalized volume of the quasifuchsian manifold
$M(X,Y)$. The formal geometric definition involves Epstein surfaces and the
mean curvature of suitable surfaces near infinity. In this paper, however, we
do not need the precise geometric construction. We only use its analytical
behavior on Teichm\"uller space, especially its first variation.

To state the variation formula, we recall the natural pairing between a
holomorphic quadratic differential $q$ and a Beltrami differential $\mu$ on a
Riemann surface $Y$:
\[
    \langle q,\mu\rangle
    :=
    \int_Y q(z)\mu(z).
\]
Geometrically, $q$ is a $(2,0)$-form and $\mu$ is a $(-1,1)$-form, so their
product is a $(1,1)$-form and can be integrated over $Y$.

\begin{thm}[First variation of the renormalized volume, {\cite{KS08,GMR17}}]
\label{thm:renormalized_var}
For any fixed $X\in\T$, the function
\[
    V_R(X,\cdot):\T\to\mathbb{R}
\]
is differentiable. If $\sigma:(-\epsilon,\epsilon)\to\T$ is a differentiable
path with $\sigma(0)=Y$, then
\begin{equation}
    \left.\frac{d}{dt}\right|_{t=0}
    V_R(X,\sigma(t))
    =
    -\operatorname{Re}
    \langle q_X(Y),\dot{\sigma}(0)\rangle.
    \label{eq:VR_variation}
\end{equation}
Here
\[
    q_X(Y)\in \Bers_Y\subset\QD_\infty(Y)
\]
is the holomorphic quadratic differential obtained by the Bers embedding of
$X$ based at $Y$, and
\[
    \dot{\sigma}(0)\in T_Y\T
\]
is represented by a Beltrami differential on $Y$.
\end{thm}

\begin{rmk}
A few comments are necessary regarding the analytical distinction of the norms
involved in this pairing. The classical infinitesimal Teichm\"uller norm is
described by the duality between integrable quadratic differentials
$\QD_1(Y)$ and Beltrami differentials modulo infinitesimally trivial ones. In
this setting, taking the supremum over the unit ball of $\QD_1(Y)$ recovers
the Teichm\"uller Finsler norm.

In contrast, the quadratic differential $q_X(Y)$ appearing in the variation
formula comes from the Bers embedding. It is naturally controlled by the
hyperbolic $L^\infty$-norm, hence belongs to $\QD_\infty(Y)$. Since $Y$ has
finite hyperbolic area, such differentials are integrable, and the pairing
\[
    \langle q_X(Y),\dot{\sigma}(0)\rangle
\]
is well-defined. Nevertheless, from the viewpoint of duality, the variation
formula shows that the renormalized volume is governed by the
$L^\infty$-geometry of Bers embeddings rather than by the
$L^1$-duality underlying the Teichm\"uller metric.
\end{rmk}

\section{A distance via renormalized volume}\label{sec:distance}
In this section, we extend the work in \cite{Mas21} to the once-punctured torus.
Let $\To\times\To$ denote the parametrization space of the space of quasi-Fuchsian once-punctured torus manifolds given by the Bers simultaneous uniformization.
In \cite{GMR17}, a definition of the renormalized volume of quasi-Fuchsian manifolds of punctured surfaces is given.
Many of the properties known for the closed case were also established for the punctured case in \cite{GMR17}.

Therefore, we may have 
\[
V_{R}:\To\times\To\to\R_{\geq 0}
\]
where $V_{R}(X,Y)$ is the renormalized volume of the quasi-Fuchsian manifold $M(X,Y)$.
Then following \cite{Mas21, Mas25}, we define
\begin{defi}\label{def:Masai_dist}
\[
d_{R}(X,Y):=\sup_{Z\in\To} \{V_{R}(X,Z) - V_{R}(Y,Z)\}.
\]
\end{defi}
By the Nehari--Kraus theorem, we have $d_{R}(X,Y)\leq 3\pi|\chi(S)|\dt(X,Y)$ (see \cite[Theorem 7.5]{Mas21} for the detail).

The goal of this section is to prove
\begin{thm}\label{thm.Mas21}
Let \(\psi\) be a pseudo-Anosov mapping.
Then we have
\begin{align}
\lim_{n\to\infty}\frac{1}{n}d_{R}(\psi^{n}X,Y) = \lim_{n\to\infty}\frac{1}{n}V_{R}(\psi^{n}X,Y).\label{eq.volR}
\end{align}
\end{thm}

In \cite[Theorem 7.10]{Mas21}, the equation \eqref{eq.volR} is proved for the closed case.
If $S$ is a closed surface, combining equation \eqref{eq.volR} with Theorem \ref{thm:Kojima-McShane} and the fact that the difference between the renormalized volume and the convex core volume is uniformly bounded \cite{SchlenkerMRL}, we have
\begin{equation}
\lim_{n\to\infty}\frac{1}{n}d_{R}(\psi^{n}X,Y) = \mathrm{vol}(M_{\psi}).\label{eq.volR_closed}
\end{equation}
See \cite{Mas21} for details.
Note that equation \eqref{eq.volR_closed} is not known for the punctured case, since the comparison result of \cite{SchlenkerMRL} has not been established for the punctured case.

In this section, we give an alternative proof of \eqref{eq.volR} for the punctured torus case using \cite{Mas25}.
For the punctured torus, the situation is much simpler due to the following fact:
\begin{thm}[\cite{Min99}]\label{thm.BersThurston}
    For the once-punctured torus, the Bers compactification is naturally (and independently of basepoint) identified with the Thurston compactification.
\end{thm}
Theorem \ref{thm.BersThurston} implies that the action of the mapping class group extends continuously to the Bers boundary.
In particular, the action of any pseudo-Anosov element has north-south dynamics on the Bers boundary (cf.\ \cite{FLP}).

Let us fix a basepoint $b\in\To$.
Then for each $Z\in\To$, the renormalized volume function defines a 1-Lipschitz function $\nu_{Z}:\To\to\R$ by
\[
\nu_{Z}(\cdot):=V_{R}(\cdot,Z) - V_{R}(b,Z).
\]
Thus, we have a map $\To\to\mathrm{Lip}^{1}_{b}(\To,d_{R})$.

Let $X,Z\in\To$ and let $\sigma:[0,T]\rightarrow\To$ be a piecewise differentiable path connecting $X$ and $b$.
Then, as observed in \cite[Proposition 6.4]{Mas21}, the variation formula for the renormalized volume \eqref{eq:VR_variation} implies
\begin{align}
\nu_{Z}(X):=\int_0^T-\mathrm{Re}\langle q_Z(\sigma(t)),\dot{\sigma}(t)\rangle dt.\label{eq:integral_formula-v}
\end{align}
where $q_Z(\sigma(t))$ is the holomorphic quadratic differential on $\sigma(t)$ obtained by the Bers embedding with respect to $\sigma(t)$ (see \S \ref{sec.TMB}).

Note that we may rewrite the distance $d_R$ as
\begin{equation}
d_{R}(X,Y) = \sup_{Z\in\To} \{\nu_{Z}(X) - \nu_{Z}(Y)\}.
\end{equation}

Our motivation for the numerical computation is to have a better understanding of the renormalized volume and the distance $d_R$.
For example, one natural question is whether $d_R$ is a geodesic metric.
Due to the $L^\infty$ nature of the definition of $d_R$, it is not clear if $d_R$ is a geodesic metric or not.
See \S \ref{sec:conjectures} below for more details.

The integral formula \eqref{eq:integral_formula-v} gives the following formula for $d_R$.
\begin{prop}\label{prop:integral_formula-dR}
For any $X,Y\in\To$ and any piecewise differentiable path $\sigma:[0,T]\to\To$ connecting $X$ and $Y$, we have
\begin{equation}
d_{R}(X,Y) = \sup_{Z\in\To} \int_0^T-\mathrm{Re}\langle q_Z(\sigma(t)),\dot{\sigma}(t)\rangle dt.
\end{equation}
\end{prop}
The formula should be compared with the integral formula for the Teichm\"uller distance in Proposition \ref{prop:integral_formula-dt}.

In \cite{Mas25}, the following proposition is proved:
\begin{prop}\label{prop:convex}
	The space $\mathrm{Lip}^{1}_{b}(\To,d_{R})$ is a compact metrizable space, and
	the map $\iota:\To\to\mathrm{Lip}^{1}_{b}(\To,d_{R})$ is injective and continuous.
	Hence, the closure of the image $\iota(\To)$ in $\mathrm{Lip}^{1}_{b}(\To,d_{R})$ is compact.
\end{prop}

We now prove the following lemma, which only holds for the case where the Teichm\"uller space is one-dimensional.
\begin{lem}\label{lem:Masai=Thurston}
The closure of the image $\iota(\To)$ in $\mathrm{Lip}^{1}_{b}(\To,d_{R})$ is homeomorphic to the Thurston compactification of $\To$.
\end{lem}
\begin{proof}
	Let $\{Z_n\}$ be a sequence in $\To$ converging to some $Z_\infty \in \overline\To^\mathrm{Th}$.
	Then, by Theorem \ref{thm.BersThurston}, the sequence $\{Z_n\}$ also converges to $Z_\infty$ in the Bers compactification.
	In other words, we have $q_{Z_n}(X)\to q_{Z_\infty}(X)$ for any $X\in\To$.
	This means that the point $Z_\infty$ determines a section on the cotangent bundle of $\To$ given by $X\mapsto q_{Z_\infty}(X)$.
	By the integral formula \eqref{eq:integral_formula-v}, we may define
	\[
		\nu_{Z_\infty}(X) := \int_0^T -\mathrm{Re}\langle q_{Z_\infty}(\sigma(t)), \dot{\sigma}(t) \rangle dt,
	\]
	where $\sigma:[0,T]\rightarrow\To$ is a piecewise differentiable path connecting $X$ and $b$.
	As we have $q_{Z_n}(X)\to q_{Z_\infty}(X)$ for any $X\in\To$, the dominated convergence theorem implies $\nu_{Z_n}(X)\to\nu_{Z_\infty}(X)$ for any $X\in\To$.
	Thus, the sequence $\{\nu_{Z_n}\}$ converges to $\nu_{Z_\infty}$ in $\mathrm{Lip}^{1}_{b}(\To,d_{R})$.
	This shows that the closure of the identity map extends continuously to a map from the Thurston compactification $\overline\To^\mathrm{Th}$ to the closure of $\iota(\To)$ in $\mathrm{Lip}^{1}_{b}(\To,d_{R})$.

	Conversely, let $\{\nu_{Z_n}\}$ be a sequence in $\iota(\To)$ converging to some $\nu_\infty$ in $\mathrm{Lip}^{1}_{b}(\To,d_{R})$.
	By the compactness of the Thurston compactification, we can assume that $\{Z_n\}$ has some accumulation point $Z_\infty \in \overline\To^\mathrm{Th}$.
	Then, by the same argument as above, we have $\nu_{Z_\infty}(X)=\nu_\infty(X)$ for any $X\in\To$.
	If there were another accumulation point $Z'_\infty \in \overline\To^\mathrm{Th}$, we would also have $\nu_{Z_\infty}(X)=\nu_{Z'_\infty}(X)$ for any $X\in\To$, where $\nu_{Z'_\infty}$ is defined by $Z'_\infty$ in the same way as $\nu_{Z_\infty}$.
	By the integral formula \eqref{eq:integral_formula-v}, this would imply $q_{Z_\infty}(X)=q_{Z'_\infty}(X)$ for any $X\in\To$, which contradicts the injectivity of the Bers embedding.
	Thus, the sequence $\{Z_n\}$ converges to $Z_\infty$ in the Thurston compactification as well.
	This shows that the closure of the identity map extends continuously to a map from the closure of $\iota(\To)$ in $\mathrm{Lip}^{1}_{b}(\To,d_{R})$ to the Thurston compactification $\overline\To^\mathrm{Th}$.
\end{proof}

\begin{proof}[Proof of Theorem \ref{thm.Mas21}]
	In \cite[Theorem 3.13]{Mas25}, it is proved that the north-south dynamics of $\psi$ on the boundary of $\overline{\iota(\To)}$ suffices to conclude that 
\begin{align*}
	\lim_{n\to\infty} \frac{1}{n}V_{R}(X,\psi^{n}X) = \lim_{n\to\infty} \frac{1}{n}d_{R}(X,\psi^{n}X).
\end{align*}
	Now by Lemma \ref{lem:Masai=Thurston}, the north-south dynamics of $\psi$ on the boundary of $\iota(\To)$ is equivalent to the north-south dynamics of $\psi$ on the Thurston boundary, which is well-known (Lemma \ref{lem.NSdym}, see also \cite{FLP}).
	This completes the proof of Theorem \ref{thm.Mas21}.
\end{proof}

\section{Computational strategy for the renormalized volume distance}\label{sec:strategy}
Our goal is to numerically compute $d_R(p,\psi p)$ for points $p$ on the Teichm\"uller geodesic axis of a pseudo-Anosov mapping class $\psi$,
and compare it with the hyperbolic volume of the mapping torus $M_\psi$.
We compute the latter using SnapPy \cite{SnapPy}.

One important observation is Theorem \ref{thm:Kojima-McShane}.
For the closed case, combined with the fact that the renormalized volume and convex core volume differ only by a bounded amount \cite{SchlenkerMRL}, we have
\begin{equation}
	\mathrm{vol}(M_{\psi}) = \lim_{n\to\infty}\frac{1}{2n}V_{R}(Q_n).\label{eq:VR=vol}
\end{equation}
However, for the punctured case, the comparison between the renormalized volume and convex core volume has not been established (see also \S \ref{sec:conjectures} below).
Assuming that \eqref{eq:VR=vol} also holds for the punctured case,
we use this relationship to investigate whether Teichm\"uller
geodesic axes are also geodesic axes for $d_R$.

In this section, we outline the strategy for our computation.
From now on, we focus on the case of the four-punctured sphere $S = S_{0,4}$.
The variation formula of the renormalized volume (Theorem \ref{thm:renormalized_var}) suggests that the renormalized volume can be computed if we have
\begin{enumerate}
	\item the Beltrami coefficient $\dot{\sigma}(0)$ of a path $\sigma$ in $\T$,
	\item the holomorphic quadratic differential $q_X(Y)$ obtained by the Bers embedding.
\end{enumerate}
The first item is rather straightforward to compute, as the Teichm\"uller space of the four-punctured sphere is one-dimensional and can be identified with the hyperbolic plane $\mathbb{H}$.
The computation is already implemented in \cite{Mas23}.

The second item, however, is more subtle.
As we discuss below, we can draw pictures of the Bers embeddings for the four-punctured sphere.
However, given two points $X, Y \in \T$, it is in general difficult to explicitly compute $q_X(Y)$, the quadratic differential giving the point in the Bers embedding.
This is because the known methods of drawing the Bers embedding are based on computations with certain criteria that tell us whether a given quadratic differential is in the image of the Bers embedding or not, and they do not provide a direct way to compute $q_X(Y)$ for given $X$ and $Y$.

Hence, instead of directly computing $q_X(Y)$ and the renormalized volume itself,
we consider the distance $d_R$ on $\T$ defined in \S \ref{sec:distance}.
The key feature of $d_R$ is that to compute $d_R$ we take the supremum over the Bers embeddings (see Proposition \ref{prop:integral_formula-dR}).
Although we do not have a direct way to compute $q_X(Y)$, we can draw the Bers embeddings, and thus the computation of the supremum can be done by investigating the boundary of the Bers embeddings.

In the next section, we explain how to draw the Bers embeddings for the four-punctured sphere.
Most of the ideas are from Komori--Sugawa \cite{KomSug04}, but we also include some additional computations related to the coupling of Beltrami coefficients and quadratic differentials that we need in order to apply Proposition \ref{prop:integral_formula-dR}.

\begin{rmk}
The picture of the Bers embedding for the once-punctured torus is drawn in \cite{KSWY06}, and the same method works for the four-punctured sphere as well.

However, we use the method of Komori--Sugawa \cite{KomSug04} since it keeps track of the boundary correspondence of the Bers embedding.
This is important for our computation when we take the supremum as in Proposition \ref{prop:integral_formula-dR}.
\end{rmk}

\section{Drawing of the Bers embeddings and computation of the renormalized volume metric}
\label{sec:numerical_computation}

To numerically analyze the renormalized volume over the Teichm\"uller space, we first visualize the Bers slice $\Bers_X$ based at $X\in\T$. 
For the once-punctured torus $S = S_{1,1}$ or the four-punctured sphere $S = S_{0,4}$, 
the complex dimension of the Teichm\"uller space $\T$ is exactly one. 
Hence, by fixing a basis $\phi_0 \in \QD_\infty(X)$, any element can be parameterized as $c \cdot\phi_0$ for a complex parameter $c \in \mathbb{C}$. 
This parameterization identifies $\Bers_X$ with a bounded domain in the complex plane. 

\subsection{Theoretical background for drawing the Bers embeddings}
\label{subsec:theoretical_framework}

We recall the method presented by Komori and Sugawa \cite{KomSug04}.
Their approach gives a practical way to compute the monodromy of projective
structures on a once-punctured torus by passing to the associated four-punctured sphere and solving the ordinary differential equation determined by
the Schwarzian derivative.

Let $\mathbb{T}_\tau = \mathbb{C}/\Lambda_\tau$ be a flat torus with
$\Lambda_\tau = \mathbb{Z} \oplus \tau\mathbb{Z}$ for $\tau \in \mathbb{H}$.
The reference once-punctured torus is
\[
    X_\tau = \mathbb{T}_\tau \setminus \{0\}.
\]
Let $\wp$ be the Weierstrass function associated with the lattice
$\Lambda_\tau$. Then $\wp$ induces a holomorphic double cover from
$\mathbb{T}_\tau$ to $\widehat{\mathbb{C}}$, branched at
\[
    \{e_1,e_2,e_3,\infty\},
\]
where
\[
    e_1=\wp(1/2), \qquad
    e_2=\wp(\tau/2), \qquad
    e_3=\wp((1+\tau)/2).
\]
By post-composing with the M\"obius transformation
\[
    A(z)=\frac{z-e_2}{e_1-e_2},
\]
we obtain a holomorphic double covering map
\[
    p=A\circ \wp : X_\tau \longrightarrow \Omega_\tau,
\]
where
\[
    \Omega_\tau
    =
    \widehat{\mathbb{C}}\setminus\{0,1,\infty,\lambda(\tau)\},
    \qquad
    \lambda(\tau)=\frac{e_3-e_2}{e_1-e_2}.
\]
Thus the once-punctured torus and the corresponding four-times punctured
sphere give the same one-dimensional Bers embedding, up to the natural
commensurability relation used by Komori--Sugawa.

The space of bounded holomorphic quadratic differentials on $\Omega_\tau$ is
one-dimensional. We use the standard basis
\[
    \phi_\lambda
    =
    \frac{dz^2}{z(z-1)(z-\lambda(\tau))}.
\]
The covering map $p$ relates this basis to the constant quadratic differential
on the torus. Indeed, using
\[
    (p'(w))^2
    =
    4(e_1-e_2)p(w)(p(w)-1)(p(w)-\lambda(\tau)),
\]
we obtain
\[
    p^*\phi_\lambda
    =
    4(e_1-e_2)\,dw^2.
\]
Equivalently, a constant quadratic differential $C\,dw^2$ on $X_\tau$ pushes
forward to
\[
    p_*(C\,dw^2)
    =
    \frac{C}{4(e_1-e_2)}
    \frac{dz^2}{z(z-1)(z-\lambda(\tau))}.
\]

We now explain precisely which differential equation has to be solved in the
Komori--Sugawa method. Let
\[
    \psi=t\phi_\lambda
    =
    \frac{t\,dz^2}{z(z-1)(z-\lambda)}
\]
be a point in the one-dimensional space of bounded quadratic differentials on
$\Omega_\tau$. 
Let $\mathbb{D}$ be the unit disk and let $\pi_2:\mathbb{D}\to\Omega_\tau$ be a universal covering map.
Let $\varphi:=\pi_2^*\psi$.  If $f_\varphi$ denotes the developing map of the corresponding projective
structure and if $g$ is a local branch of $f_\varphi\circ \pi^{-1}_2$, then the chain
rule for the Schwarzian derivative gives
\[
    \pi_2^*\psi
    =
    S(f_\varphi)
    =
    \pi_2^*(Sg)+S\pi.
\]
Following Komori--Sugawa, we denote by $\nu_\lambda$ the uniformizing
connection of $\Omega_\tau$, characterized by
\[
    S\pi=-\pi_2^*\nu_\lambda.
\]
Hence
\[
    Sg=\nu_\lambda+\psi.
\]

The uniformizing connection has the form
\[
    \nu_\lambda(z)
    =
    \frac{1}{2z^2(z-1)^2}
    +
    \frac{1}{2(z-\lambda)^2}
    +
    \frac{c(\lambda)}{z(z-1)(z-\lambda)},
\]
where $c(\lambda)$ is called the accessory parameter of the four-punctured sphere $\Omega_\tau$. 
Therefore
\[
    Sg
    =
    \frac{1}{2z^2(z-1)^2}
    +
    \frac{1}{2(z-\lambda)^2}
    +
    \frac{t+c(\lambda)}{z(z-1)(z-\lambda)}.
\]
Consequently, the second-order linear differential equation whose monodromy
has to be computed is
\begin{equation}\label{eq:KS_Schwarzian_ODE}
    2y''(z)
    +
    \left\{
    \frac{1}{2z^2(z-1)^2}
    +
    \frac{1}{2(z-\lambda)^2}
    +
    \frac{t+c(\lambda)}{z(z-1)(z-\lambda)}
    \right\}y(z)
    =
    0.
\end{equation}
This is the Schwarzian differential equation used by Komori--Sugawa. The
parameter $t$ is the coordinate in the Bers embedding, 
while $c(\lambda)$ is the accessory parameter determined by the conformal structure of $\Omega_\tau$.

For numerical computation, one may equivalently transform
\eqref{eq:KS_Schwarzian_ODE} into Heun's differential equation. Setting
\[
    u(z)
    =
    \frac{y(z)}{\sqrt{z(z-1)(z-\lambda)}},
\]
the equation becomes
\begin{equation}\label{eq:KS_Heun_ODE}
    u''
    +
    \left(
        \frac{1}{z}
        +
        \frac{1}{z-1}
        +
        \frac{1}{z-\lambda}
    \right)u'
    +
    \frac{2z+t+c(\lambda)-1}
    {2z(z-1)(z-\lambda)}
    u
    =
    0.
\end{equation}
Thus, the monodromy can be computed either from the Schwarzian equation
\eqref{eq:KS_Schwarzian_ODE} or, after the above change of unknown function,
from the Heun equation \eqref{eq:KS_Heun_ODE}.
In what follows, for simplicity, we refer to both the Schwarzian differential equation
\eqref{eq:KS_Schwarzian_ODE} and its equivalent form
\eqref{eq:KS_Heun_ODE} as Heun's equation.

To evaluate the variation of the renormalized volume and to normalize the
$L^\infty$-norm later in our analysis, we must also relate the norms over
$\Omega_\tau$ and $X_\tau$. Since $p$ is a degree-$2$ covering, we obtain the
following exact evaluation of the $L^1$-norm on $\Omega_\tau$.

\begin{prop} \label{prop:L1_norm}
Let
\[
    \phi_{\lambda}
    =
    \frac{dz^2}{z(z-1)(z-\lambda(\tau))}
    \in \QD_1(\Omega_\tau)
\]
be the standard basis of quadratic differentials on $\Omega_\tau$. Then its
$L^1$-norm is given by
\[
    \|\phi_{\lambda}\|_{L^1(\Omega_\tau)}
    =
    \int_{\Omega_\tau}
    \frac{1}{|z(z-1)(z-\lambda(\tau))|}\,dxdy
    =
    2|e_1-e_2|\operatorname{Im}(\tau).
\]
\end{prop}

\begin{proof}
Set
\[
    q(z)=\frac{1}{z(z-1)(z-\lambda(\tau))}.
\]
Since
\[
    p=A\circ\wp:\mathbb{T}_\tau\setminus\{0\}\longrightarrow \Omega_\tau
\]
is a degree-$2$ holomorphic covering, pulling the integral back to
$\mathbb{T}_\tau$ gives
\[
    \int_{\Omega_\tau}|q(z)|\,dxdy
    =
    \frac{1}{2}
    \int_{\mathbb{T}_\tau}
    |q(p(w))|\,|p'(w)|^2\,dudv.
\]
Here the factor $1/2$ appears because the map $p$ has degree $2$.

By the standard identity for the Weierstrass $\wp$-function after the
normalization $p=A\circ\wp$, we have
\[
    (p'(w))^2
    =
    4(e_1-e_2)p(w)(p(w)-1)(p(w)-\lambda(\tau)).
\]
Therefore
\[
    q(p(w))(p'(w))^2
    =
    4(e_1-e_2),
\]
and hence
\[
    |q(p(w))|\,|p'(w)|^2
    =
    4|e_1-e_2|.
\]
It follows that
\[
    \int_{\Omega_\tau}|q(z)|\,dxdy
    =
    \frac{1}{2}
    \int_{\mathbb{T}_\tau}
    4|e_1-e_2|\,dudv.
\]
Since the flat area of
\[
    \mathbb{T}_\tau=\mathbb{C}/(\mathbb{Z}\oplus\tau\mathbb{Z})
\]
is $\operatorname{Im}(\tau)$, we obtain
\[
    \int_{\Omega_\tau}|q(z)|\,dxdy
    =
    2|e_1-e_2|\operatorname{Im}(\tau).
\]
This proves the assertion.
\end{proof}

Recall that in Theorem \ref{thm:renormalized_var} and Proposition
\ref{prop:integral_formula-dR}, the first variation of the renormalized volume,
or of the distance $d_R$ along a path $\sigma(t)$, is expressed by the real part
of the pairing
\[
    -\operatorname{Re}
    \langle q_X(Y),\dot{\sigma}(t)\rangle.
\]
To compute this pairing, we need to express the tangent vector
$\dot{\sigma}(t)$ as a Beltrami differential on $\Omega_\tau$.

\begin{prop}\label{prop:Beltrami}
Let $\mathcal{T}(S_{0,4})$ be the Teichm\"uller space of the four-punctured sphere. For a Teichm\"uller geodesic joining
$\tau,\tau'\in\mathbb{H}$, the corresponding Beltrami differential on
\[
    \Omega_\tau
    =
    \widehat{\mathbb{C}}\setminus\{0,1,\infty,\lambda(\tau)\}
\]
is represented by
\[
    \nu(z)
    =
    -
    \frac{\tau'-\tau}{\tau'-\bar{\tau}}
    \frac{
        (e_1-e_2)z(z-1)(z-\lambda(\tau))
    }{
        |(e_1-e_2)z(z-1)(z-\lambda(\tau))|
    }.
\]
\end{prop}

\begin{proof}
The Teichm\"uller deformation from $\tau$ to $\tau'$ on the flat torus
$\mathbb{T}_\tau$ is represented by the constant Beltrami coefficient
\[
    \mu(w)
    =
    -
    \frac{\tau'-\tau}{\tau'-\bar{\tau}}.
\]
The Beltrami differential on $\Omega_\tau$ is obtained by pushing this
coefficient forward by $p$. Thus
\[
    \nu(z)
    =
    p_*\left(\mu(w)\frac{d\bar{w}}{dw}\right)
    =
    \mu(w)\frac{p'(w)}{\overline{p'(w)}}
    =
    \mu(w)\frac{(p'(w))^2}{|p'(w)|^2}.
\]
Using
\[
    (p'(w))^2
    =
    4(e_1-e_2)z(z-1)(z-\lambda(\tau)),
\]
we obtain the desired formula.
\end{proof}

A priori, evaluating the coupling
\[
    \langle q_X(Y),\nu\rangle
    =
    \int_{\Omega_\tau}q_X(Y)(z)\nu(z)\,dxdy
\]
requires a two-dimensional integral over $\Omega_\tau$. In the present
one-dimensional setting, however, the integral can be evaluated explicitly.

\begin{prop}\label{prop:coupling}
Let
\[
    \phi_\lambda
    =
    \frac{dz^2}{z(z-1)(z-\lambda(\tau))}
\]
be the standard basis of quadratic differentials on $\Omega_\tau$, and let
$\nu$ be the Beltrami differential obtained in Proposition
\ref{prop:Beltrami}. Then
\[
    \int_{\Omega_\tau}\phi_\lambda(z)\nu(z)\,dxdy
    =
    2(e_1-e_2)
    \left(
        -
        \frac{\tau'-\tau}{\tau'-\bar{\tau}}
    \right)
    \operatorname{Im}(\tau).
\]
Consequently, for a quadratic differential $t\phi_\lambda$,
\[
    \langle t\phi_\lambda,\nu\rangle
    =
    2t(e_1-e_2)
    \left(
        -
        \frac{\tau'-\tau}{\tau'-\bar{\tau}}
    \right)
    \operatorname{Im}(\tau).
\]
\end{prop}

\begin{proof}
Pulling the integral back by the degree-$2$ covering
$p:\mathbb{T}_\tau\to\Omega_\tau$, we obtain
\[
    \int_{\Omega_\tau}\phi_\lambda(z)\nu(z)\,dxdy
    =
    \frac{1}{2}
    \int_{\mathbb{T}_\tau}
    p^*\bigl(\phi_\lambda(z)\nu(z)\,dxdy\bigr).
\]
Since
\[
    p^*\phi_\lambda
    =
    4(e_1-e_2)\,dw^2
\]
and
\[
    p^*\nu
    =
    -
    \frac{\tau'-\tau}{\tau'-\bar{\tau}}
    \frac{(p'(w))^2}{|p'(w)|^2},
\]
the factor coming from the area element cancels the denominator
$|p'(w)|^2$. Hence the pulled-back integrand is constant:
\[
    4(e_1-e_2)
    \left(
        -
        \frac{\tau'-\tau}{\tau'-\bar{\tau}}
    \right)dudv.
\]
Therefore
\[
    \int_{\Omega_\tau}\phi_\lambda(z)\nu(z)\,dxdy
    =
    \frac{1}{2}
    \int_{\mathbb{T}_\tau}
    4(e_1-e_2)
    \left(
        -
        \frac{\tau'-\tau}{\tau'-\bar{\tau}}
    \right)dudv.
\]
Since
\[
    \operatorname{Area}(\mathbb{T}_\tau)=\operatorname{Im}(\tau),
\]
we obtain
\[
    \int_{\Omega_\tau}\phi_\lambda(z)\nu(z)\,dxdy
    =
    2(e_1-e_2)
    \left(
        -
        \frac{\tau'-\tau}{\tau'-\bar{\tau}}
    \right)
    \operatorname{Im}(\tau).
\]
\end{proof}

\begin{rmk}\label{rmk:beltrami_angle}
The factor
\[
    -
    \frac{\tau'-\tau}{\tau'-\bar{\tau}}
\]
has constant argument along the Teichm\"uller geodesic joining $\tau$ and
$\tau'$. Geometrically, this follows from the inscribed angle theorem. Hence,
in numerical computations, we may use the endpoint of the geodesic to determine
the direction of the Beltrami differential and then normalize its norm to be
$1$.
\end{rmk}

\section{Algorithms}\label{sec:algorithms}
In this section, we describe the algorithm for visualizing the Bers embeddings and computing the metric $d_R$. 
We first outline several essential steps, and then demonstrate how to integrate them to evaluate the metric.
Sections \ref{sec:monodromy}, \ref{sec:accessory}, and \ref{sec:pleating} are based on the methods of Komori--Sugawa \cite{KomSug04}.
\subsection{Monodromy}\label{sec:monodromy}
Heun's ODE \eqref{eq:KS_Schwarzian_ODE} is a second-order linear ordinary differential equation with parameter $c$ having regular singular points at $0$, $1$, $\lambda(\tau)$, and $\infty$. 
Given a non-trivial loop $\gamma$ in $\Omega_\tau$, we can numerically integrate the equation along $\gamma$ to obtain the monodromy representation $\rho_c(\gamma)$, which is a $2 \times 2$ matrix that describes how the solutions transform when analytically continued along $\gamma$.
See \cite[Section 2]{KomSug04} for more details on the monodromy representation.

For the practical computation, we should fix a base point $\ast\in\Omega_\tau$ for the fundamental group $\pi_1(\Omega_\tau, \ast)$.
The monodromy representation $\rho_c:\pi_1(\Omega_\tau,\ast) \to \mathrm{SL}(2,\mathbb{C})$ depends on the parameters $c$ and $\lambda(\tau)$.

We decompose the loop $\gamma$ into a concatenation of line segments and circular arcs in the complex plane, and we solve Heun's ODE along such segments and arcs.
The following proposition is obtained by a straightforward computation using the Cauchy-Riemann equations.
\begin{prop}\label{prop:heun_ode}
Let 
\[
\phi(z) = \frac{1}{2z^2(z-1)^2}+\frac{1}{2(z-\lambda(\tau))^2}+\frac{c}{z(z-1)(z-\lambda(\tau))}.
\]
Then, Heun's ODE \eqref{eq:KS_Schwarzian_ODE} can be rewritten as follows:
\begin{enumerate}
	\item Along a radial line segment $z = re^{i\theta_0}$ ($\theta_0$ is constant), Heun's ODE becomes
			\[
			\frac{\partial^2 u}{\partial r^2}  = - \frac{1}{2} e^{2i\theta_0} \phi u.
			\]
	\item Along a circular arc $z = r_0 e^{i\theta}$ ($r_0$ is constant), Heun's ODE becomes
			\[
			\frac{\partial^2 u}{\partial \theta^2}  = \frac{1}{2} r_0^2 e^{2i\theta} \phi u +i\frac{\partial u}{\partial \theta}.
			\]
\end{enumerate}
\end{prop}

\begin{algorithm}[H]
\caption{Computation of the monodromy representation $\rho_c$ for a given parameter $c$ and a loop $\gamma$ in $\pi_1(\Omega_\tau,\ast)$.}
\label{alg:monodromy}
\begin{algorithmic}[1]
    \Require A parameter $c \in \mathbb{C}$, quadratic differential 
	$\phi(z) = \frac{1}{2z^2(z-1)^2}+\frac{1}{2(z-\lambda(\tau))^2}+\frac{c}{z(z-1)(z-\lambda(\tau))}$, and an element $\gamma \in \pi_1(\Omega_\tau,\ast)$.
    \Ensure The monodromy representation $\rho_c(\gamma)$ corresponding to the parameter $c$.
    \Statex \hrulefill
    \State $\gamma$ is represented as a concatenation of line segments and circular arcs in the complex plane, say $\gamma = \gamma_1 * \gamma_2 * \cdots * \gamma_k$.
	\State Using Proposition \ref{prop:heun_ode}, numerically integrate Heun's ODE $u''(z) + \frac{1}{2} \phi(z) u(z) = 0$ along each $\gamma_i$, to obtain the monodromy matrix $M_i$ corresponding to $\gamma_i$.
	\State The monodromy representation $\rho_c(\gamma)$ is given by the product of the monodromy matrices: $\rho_c(\gamma) = M_1 M_2 \cdots M_k$.
\end{algorithmic}
\end{algorithm}
\subsection{Accessory parameter}\label{sec:accessory}
We follow the strategy of Komori--Sugawa \cite[Section 6]{KomSug04} to find the accessory parameter $a_\lambda$ for a given $\lambda\in\mathbb{C}$.
Given any parameter $c$, we can compute the monodromy representation $\rho_c$ for a set of generators of $\pi_1(\Omega_\tau,\ast)$.
A parameter $a_\lambda$ is called an {\em accessory parameter} if the monodromy representation $\rho_{a_\lambda}$ is conjugate to a Fuchsian representation.
Thanks to the theory of Markov triples (see e.g. \cite[Section 2.3]{KSWY06}),
if we verify that certain hyperbolic generators of $\pi_1(\Omega_\tau,\ast)$ under $\rho_c$ have traces with vanishing imaginary parts, then $\mathrm{tr}(\rho_c(\gamma))$ is real for any $\gamma \in \pi_1(\Omega_\tau,\ast)$.
Furthermore, by the Ahlfors--Weill theorem, the representation $\rho_c$ is discrete and faithful provided that $c$ is sufficiently close to the accessory parameter.

Therefore, to find such an accessory parameter, we may start with a reasonable initial guess and can use an optimization method to minimize the sum of the squares of the imaginary parts of the traces of the monodromy matrices corresponding to the generators.

We use the fact that the accessory parameter is known for some special values of $\lambda$.
For example, for $\lambda=-1$, the accessory parameter is known to be $a_\lambda=1$ (see \cite[Example 4.1]{KomSug04}).
It is also known that the accessory parameter depends continuously on $\lambda$ \cite{Kra}.
We may therefore compute the accessory parameter for a given $\lambda$
by connecting $\lambda$ to $-1$ by a path with decomposition $b_0 = -1, b_1, \ldots, b_n = \lambda$, and iteratively computing the accessory parameter for $b_i$ using the accessory parameter for $b_{i-1}$ as the initial guess.

\begin{algorithm}[H]
\caption{Accessory parameter}
\label{alg:accessory}
\begin{algorithmic}[1]
    \Require The modulus $\lambda(\tau)\in\mathbb{C}$ of the four-punctured sphere.
    \Ensure The accessory parameter $a_\lambda$.
    \Statex \hrulefill
    \State Compute an initial guess $c$ for the accessory parameter.
	\While{not converged}
		\State Compute the monodromy representation $\rho_c$ for a set of generators of $\pi_1(\Omega_\tau,\ast)$ using Algorithm \ref{alg:monodromy}.
	    \State Compute the objective function, which for example is the sum of the squares of the imaginary parts of the traces of the monodromy matrices corresponding to the generator elements (any function that ensures that the imaginary parts vanish would work).
	    \State Update $c$ using an optimization method (e.g., \texttt{scipy.optimize}) to minimize the objective function.	
	\EndWhile
\end{algorithmic}
\end{algorithm}

\subsection{Hyperbolic metric and $L_\infty$ norm}\label{sec:hyp_metric}
To compute the hyperbolic metric on $\Omega_\tau$, we use the accessory parameter $a_\lambda$ obtained from Algorithm \ref{alg:accessory}.
The accessory parameter gives a Fuchsian representation $\rho_\lambda:=\rho_{a_\lambda}$.
Since $\Omega_\tau$ is a four-punctured sphere, we can explicitly compute three different parabolic elements in $\rho_{\lambda}(\pi_1(\Omega_\tau,\ast))<\mathrm{SL}(2,\mathbb{C})$ corresponding to the three punctures $0$, $1$, and $\infty$ of $\Omega_\tau$.
By conjugating the representation $\rho_{\lambda}$, we can assume that these three parabolic elements have fixed points at $0$, $1$, and $\infty$ respectively on $\hat{\mathbb{C}}$.
Then the Fuchsian representation would have the real line as the limit set.
The hyperbolic density function $w_\lambda$ on $\Omega_\tau$ can be computed by pulling back the hyperbolic metric on the upper half-plane $\mathbb{H}$ via the developing map associated with the representation $\rho_{\lambda}$.

\begin{figure}[ht]
\centering
\includegraphics[width=0.8\textwidth]{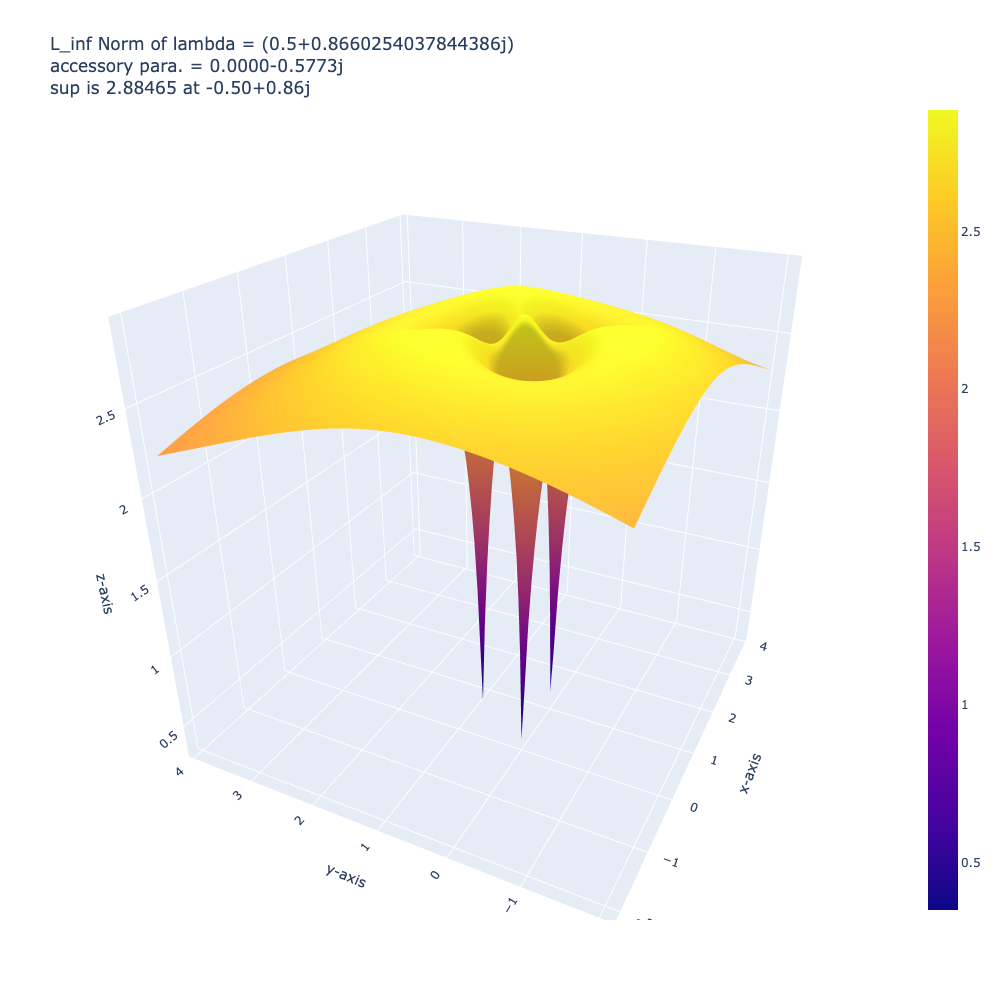}
\caption{The graph of ${|\phi(z)|}/{w_\lambda(z)^2}$.}
\label{fig:hyp}
\end{figure}

Once we have the hyperbolic metric, we can compute the $L_\infty$ norm of a quadratic differential $\phi(z) dz^2$ on $\Omega_\tau$.
See Figure \ref{fig:hyp} for an example of the computation of the $L_\infty$ norm of $\phi(z)$.
The graph depicts the function
$\frac{|\phi(z)|}{w_\lambda(z)^2}$
whose supremum gives the $L_\infty$ norm of $\phi(z) dz^2$.

\subsection{Pleating rays}\label{sec:pleating}
The accessory parameter $a_\lambda$ obtained from Algorithm \ref{alg:accessory} gives us the ``center'' of the Bers embedding.
From the center, we draw the pleating rays.
We can only compute the rays corresponding to the simple closed curves on the four-punctured sphere, which are parameterized by $\Q\cup\{\infty\}$.
Each $r \in \Q \cup \{\infty\}$ corresponds to an element of $\pi_1(\Omega_\tau,\ast)$, which we denote by $\gamma_r$.

\begin{figure}[ht]
\centering
\includegraphics[width=0.8\textwidth]{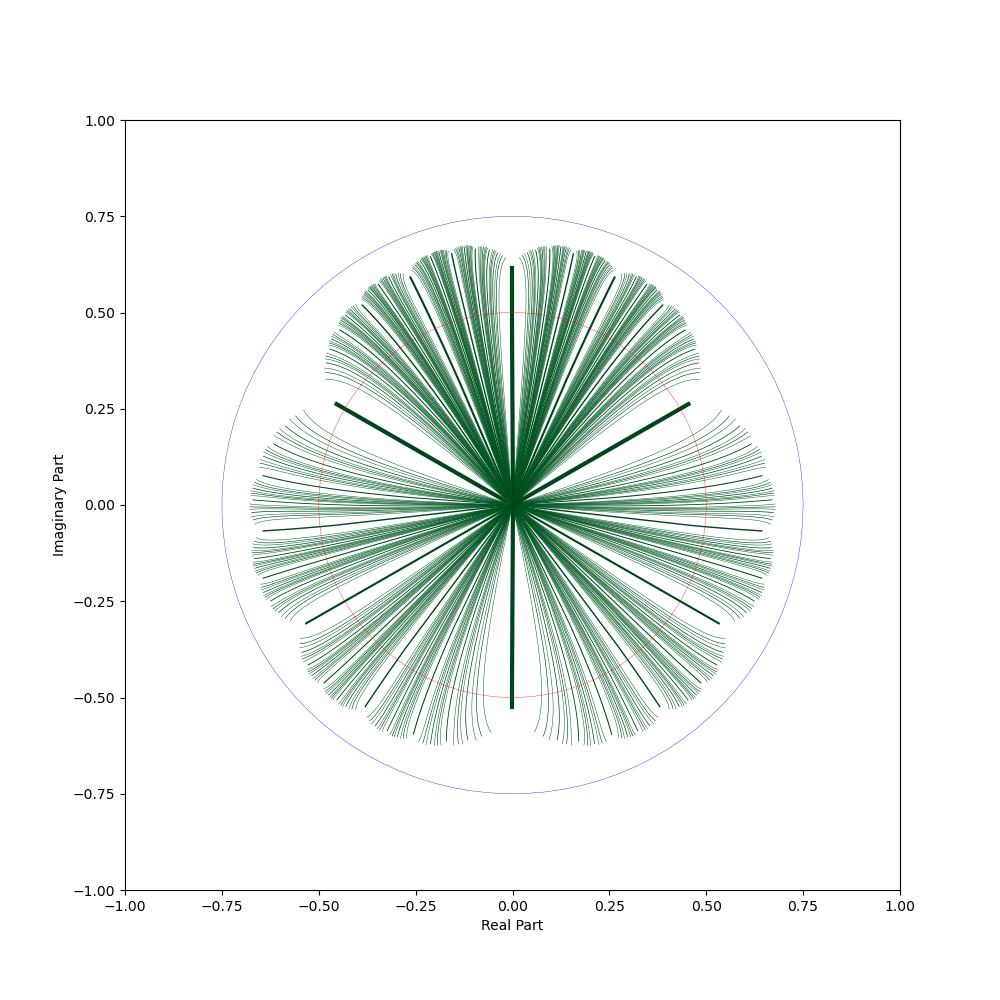}
\caption{The pleating rays and the Bers embedding for $\tau = \frac{1-\sqrt{-3}}{2}$.
The inner red circle has radius $1/2$, and the outer blue circle has radius $3/4$ 
(c.f. Ahlfors--Weill theorem and Nehari's theorem (see \S \ref{sec.TMB})).
The outer radius is much smaller than $3/2$, which is ensured by Nehari's theorem.
}
\label{fig:pleating}
\end{figure}

\begin{algorithm}[H]
\caption{Pleating rays}
\label{alg:pleating}
\begin{algorithmic}[1]
    \Require The accessory parameter $a_\lambda$ for the modulus $\lambda(\tau)$, and a rational number $r \in \Q \cup \{\infty\}$.
    \Ensure The rational pleating ray corresponding to $r$, denoted by $\mathrm{ray}_r$.
    \Statex \hrulefill
    \State Find a point $c$ on a small sphere around $a_\lambda$ whose monodromy representation $\rho_c$ satisfies $\mathrm{Im}(\mathrm{tr}(\rho_c(\gamma_r)))=0$.
	\While{$\mathrm{Re}(\mathrm{tr}(\rho_c(\gamma_r))) > 2$}
		\State Find a point $c'$ on a small sphere around $c$ whose monodromy representation $\rho_{c'}$ satisfies $\mathrm{Im}(\mathrm{tr}(\rho_{c'}(\gamma_r)))=0$.
	    \State Update $c$ to $c'$.
	\EndWhile
	\State In general, the final point $c_n$ satisfies $\mathrm{Re}(\mathrm{tr}(\rho_{c_n}(\gamma_r)))<2$.
	\State We use an optimization method around $c_{n-1}$, the second last point, to find a point $c_\mathrm{parab}$ with $\mathrm{tr}(\rho_{c_\mathrm{parab}}(\gamma_r))=2$.
\end{algorithmic}
\end{algorithm}
By drawing the pleating rays for a large number of rational numbers, we can visualize the Bers embedding (see Figure \ref{fig:pleating}).

\subsection{Computation of the distance $d_R$}\label{sec:distance_computation}
The distance $d_R$ is the main object of our interest.
We now have all the necessary tools to compute the distance $d_R$ on $\T$.
Let $\psi:S_{0,4} \to S_{0,4}$ be a pseudo-Anosov mapping class, and $\alpha(\psi)$ be the invariant axis of $\psi$ in the Teichm\"uller space.
Using the algorithms described above, we can compute the distance $d_R(X,\psi X)$ for $X\in\alpha(\psi)$.

\begin{enumerate}
    \item \textbf{Setup of the matrix and invariant axis for pseudo-Anosov mapping class.}
	Any pseudo-Anosov mapping class $\psi$ on $S_{0,4}$ can be represented by a matrix $A \in \mathrm{SL}(2, \mathbb{Z})$ with trace greater than $2$:
    \[
    A \in \mathrm{SL}(2, \mathbb{Z}) \quad \text{with} \quad \operatorname{tr}(A) > 2.
    \]
    Let $\ell_A = 2 \log \frac{\operatorname{tr}(A) + \sqrt{\operatorname{tr}(A)^2 - 4}}{2}$ be the translation length of $\psi$. 
	The invariant axis of $\psi$ in the Teichm\"uller space $\HH$ can be obtained as the hyperbolic geodesic connecting the two fixed points of $A$ on the boundary $\partial \HH$.
    
    \item \textbf{Draw Bers embedding along the invariant axis.}
    By using the theory of the Farey tree, we enumerate the simple closed curves on $S_{0,4}$ parametrized by rational numbers.
	Let $Q_F$ be the set of rational numbers so obtained.
    We decompose the fundamental domain of the invariant axis $\alpha(A)$ into discrete points $\{\tau_1,\tau_2,\ldots,\tau_n\}$.
    For each $\tau_i$, we visualize the Bers embedding by drawing the pleating rays for all rational numbers in $Q_F$ using the algorithms described in Section \ref{sec:pleating}.

	\begin{rmk}
	The computation of Bers embeddings is highly resource-intensive. 
	In our implementation, computing the Bers embeddings each with 512 pleating rays for 50 discrete points along the fundamental domain required approximately 4,500 CPU-hours. 
	This calculation was executed using 9 cores in parallel on an Apple M2 processor, and the total computation time was around 500 hours.
	The codes are available at \cite{MM_code}.

	To optimize the process, we exploited the geometric symmetry of the image of the Teichm\"uller geodesic axis $\alpha(A)$ in $\mathbb{C} \setminus \{0,1\}$; for further details, see the figures in \S \ref{sec:results}.
	\end{rmk}
    
    \item \textbf{Coupling and integration.}
	For each point $\tau_i$ of the fundamental domain of $\alpha(A)$, we first compute the Beltrami differential $\nu(\tau_i)$ using Proposition \ref{prop:Beltrami}. The distance $d_R$ is then estimated by:
    \begin{itemize}
        \item fixing a rational number $r \in Q_F$;
        \item for each discrete point $\tau_i$, letting $q_r(\tau_i) \in \QD_\infty(\tau_i)$ denote the boundary point of the pleating ray corresponding to $r$;
        \item computing the coupling $v_r(\tau_i) = \langle q_r(\tau_i), \nu(\tau_i) \rangle$ using Proposition \ref{prop:coupling};
        \item approximating the integral of $-\mathrm{Re}(v_r(\tau_i))$ over the fundamental domain of $\alpha(A)$ using a Riemann sum;
        \item taking the supremum over $r \in Q_F$, which yields the distance $d_R(X, \psi X)$ (see Proposition \ref{prop:integral_formula-dR}).
    \end{itemize}
\end{enumerate}

\section{Questions which motivate the numerical computation}\label{sec:conjectures}
Our goal is to compute $d_R(p,\psi p)$ where $p$ is a point on the Teichm\"uller geodesic axis of a pseudo-Anosov map $\psi$.
As we explained in \S \ref{sec:distance}, the renormalized volume itself is difficult to compute numerically: we do not know how to compute the Schwarzian derivative $q_X(Y)$ for given $X, Y \in \T$.
Hence, we instead compute the distance $d_R$ on $\T$ defined in \S \ref{sec:distance}, which is defined by taking the supremum over the pleating rays on the Bers embeddings.
It is worth noting that $d_R$ is an incomplete metric \cite{Mas21}, and the $L^\infty$ nature of $d_R$ makes it difficult to see if $d_R$ is a length metric or not.
Therefore, we may not directly use the Hopf-Rinow theorem to have the existence of geodesics with respect to $d_R$.
Let us recall a question from \cite{Mas21}.
\begin{question}[{\cite[Question 8.1]{Mas21}}]\label{question:geod}
Is the distance $d_R$ on $\T$ a geodesic metric?
\end{question}
One motivation of our numerical computation is to understand the geodesic property of $d_R$ better.

As we discussed in \S \ref{sec:distance} and \S \ref{sec:strategy}, we assume the following conjecture:
\begin{conj}\label{conj:VR=VC}
	There exists a constant $C$ such that for any $X, Y \in \T$, we have
	\[
	|V_R(X,Y) - \Vol(\core(Q(X,Y)))| \le C.
	\]
In particular, by combining with Theorem \ref{thm:Kojima-McShane}, we have
\begin{equation}\label{eq:VR=VC}
\lim_{n\to\infty}\frac{1}{n}V_{R}(Q(X, \psi^{n}(X) )) = \mathrm{vol}(M_\psi).
\end{equation}
\end{conj}

Assuming Conjecture \ref{conj:VR=VC}, the stable translation length of $\psi$ with respect to $d_R$ equals $\mathrm{vol}(M_\psi)$.
If $\psi$ admits a geodesic axis with respect to $d_R$, then $d_R(p,\psi p)=\mathrm{vol}(M_\psi)$ for every point $p$ on that axis.
The analogy between \eqref{eq:integral_formula-d} and \eqref{eq:integral_formula-dt} motivates the following questions.
\begin{question}\label{question:axis}
    Let $\psi$ be a pseudo-Anosov map.
\begin{enumerate}
    \item Does $\psi$ have a geodesic axis $\alpha(\psi)$ in the Teichm\"uller space $\T$ with respect to the distance $d_R$?
    \item Is the Teichm\"uller geodesic axis of \(\psi\) also a geodesic with respect to \(d_R\)?
\end{enumerate}
\end{question}

In our numerical experiments, we take a point $p$ on the Teichm\"uller geodesic axis of $\psi$ and compute $d_R(p, \psi(p))$.
Assuming Conjecture \ref{conj:VR=VC}, the triangle inequality implies that the stable translation length satisfies
\[
\Vol(M_\psi) = \lim_{n\to\infty}\frac{1}{n}d_R(p, \psi^n(p)) \leq d_R(p, \psi(p)),
\]
and equality holds if the answer to Question \ref{question:axis} (2) is positive.
We compare the numerical values of $d_R(p, \psi(p))$ with $\Vol(M_\psi)$ computed by SnapPy \cite{SnapPy} in Table \ref{table:results}.
Our numerical results suggest that the answer to Question \ref{question:axis} (2) is negative in general: for the braid $[1,-2,1]$, our numerical experiments indicate a strict inequality

\[
d_R(p, \psi(p)) > \Vol(M_\psi),
\]
and the direction attaining the supremum deviates from the stable lamination $\tau_+(\psi)$.
On the other hand, for the braid $[1,1,-2,-2]$, the computed value of $d_R(p, \psi(p))$ agrees with $\Vol(M_\psi)$ within discretization error, and the supremum is attained in the direction which is very close to $\tau_+(\psi)$.
This indicates that while the distance $d_R$ and the Teichm\"uller metric $\dt$ generally have different geodesic axes, their axes can coincide for pseudo-Anosov maps with high symmetry.

It is still natural to ask if the distance $d_R$ is a geodesic metric or not.
One way to have a geodesic metric is to consider a Finsler metric.
\begin{defi}[Finsler metric induced by the renormalized volume]
Given a tangent vector $\mu \in T_X \T$, which is a Beltrami differential, we define the Finsler norm $F(\mu)$ by
\[
F(\mu) = \sup_{Y \in \T} {-\operatorname{Re} \langle q_Y(X), \mu \rangle}.
\]
The function $F$ defines a Finsler metric on $\T$, and we denote by $d_{FR}$ the associated possibly asymmetric path metric.
\end{defi}
As we observed in Proposition \ref{prop:integral_formula-dR}, the distance $d_R$ is obtained by taking the supremum after integrating the coupling.
On the other hand, $d_{FR}$ is obtained by taking the supremum pointwise.
Therefore, we easily have the following inequality:
\begin{prop}\label{prop:dR-dFR}
For any $X, Y \in \T$, we have
\[
d_R(X,Y) \le d_{FR}(X,Y).
\]
\end{prop}

Our numerical experiments also motivate the following question, which is a concrete version of \cite[Question 8.7]{Mas21}.
\begin{question}\label{question:dR=dFR}
Is the distance $d_R$ equal to the Finsler path metric $d_{FR}$?
\end{question}

\section{Computational results}\label{sec:results}
\begin{table}[ht]
\centering
\begin{tabular}{|l|c|c|c|c|}
\hline
braid word & $\mathrm{vol}(M_\psi)$& $d_R(p, \psi(p))$ & $\tau_+(\psi)\in\R$& direction of $\sup\in\R$\\
\hline
[1,1,-2,-2] & 7.327724 & 7.3273675503 & 2.414214 & 2.41935483871 \\
\hline
[1,-2] & 4.059766 & 4.0475821140 & 1.618034 & 1.61764705882 \\
\hline
[1,-2,1] & 5.333489 & 5.3960911035 & 1.732051 & 3.58823529412 \\
\hline
\end{tabular}
\caption{The volume is computed by SnapPy. The direction of the stable lamination $\tau_+(\psi)$ is determined by the eigenvector of $\psi$.
The distance $d_R(p, \psi(p))$ where $p$ is on the geodesic axis of $\psi$ and the direction of the supremum are computed by our numerical algorithm.}
\label{table:results}
\end{table}

We apply the numerical algorithm described in \S \ref{sec:algorithms} to a specific pseudo-Anosov mapping class $\psi$ on the four-punctured sphere, which is represented by a hyperbolic matrix $A \in \mathrm{SL}(2, \mathbb{Z})$.
Given a matrix $A$ corresponding to a pseudo-Anosov map, we have the following data:
\begin{prop}
	Let $A\in \mathrm{SL}(2,\Z)$ be a hyperbolic matrix corresponding to a pseudo-Anosov map $\psi$ on the four-punctured sphere. Then we have the following data associated with $\psi$:
\begin{itemize}
	\item The eigenvalues $\lambda_+(\psi) > 1$ and $\lambda_-(\psi) < 1$ of $A$, which determine the stretch factor of $\psi$.
	\item The directions of the stable and unstable laminations are given by the eigenvectors corresponding to $\lambda_+(\psi)$ and $\lambda_-(\psi)$ respectively.
	\item The translation length $\ell_A$ of $\psi$ in the Teichm\"uller space is given by $\ell_A = 2 \log \lambda_+(\psi)$.
	\item The endpoints $\tau_+$ and $\tau_-$ of the invariant Teichm\"uller geodesic axis of $\psi$ in the upper-half plane model of the Teichm\"uller space are the solutions to the equation $A \cdot \tau = \tau$ where $A$ acts on $\mathbb{H}$ by a fractional linear transformation.
\end{itemize}
\end{prop}

Using the algorithm described in \S \ref{sec:algorithms},
we numerically estimate $d_R(p,\psi p)$ for a point $p$ on the
Teichm\"uller geodesic axis of $\psi$ and compare the result with
$\mathrm{vol}(M_\psi)$, computed using SnapPy.
The results are summarized in Table \ref{table:results}. 

Let us comment on the numerical values in Table \ref{table:results}:
\begin{itemize}
    \item For the braid $[1,1,-2,-2]$, the computed distance $d_R(p, \psi(p)) \approx 7.327368$ is remarkably close to $\mathrm{vol}(M_\psi) \approx 7.327724$ (within $0.005\%$), and the rational direction attaining the supremum ($75/31 \approx 2.419355$) closely approximates the endpoint $\tau_+(\psi) = 1+\sqrt{2} \approx 2.414214$ of the Teichm\"uller axis. 
          Note that the slight underestimate $d_R(p, \psi(p)) < \mathrm{vol}(M_\psi)$ is due to taking the supremum over a finite subset of $512$ rational pleating rays and approximating the integral by a Riemann sum with $50$ subdivisions. 
          This suggests that for $[1,1,-2,-2]$, the Teichm\"uller geodesic axis indeed coincides with a geodesic axis for $d_R$, likely owing to the symmetry of the braid word $\sigma_1^2\sigma_2^{-2}$.
    \item For the braid $[1,-2]$, the computed distance $d_R(p, \psi(p)) \approx 4.047582$ is close to $\mathrm{vol}(M_\psi) \approx 4.059766$ (within $0.30\%$), and the rational direction attaining the supremum ($55/34 \approx 1.617647$) closely approximates $\tau_+(\psi) = \frac{1+\sqrt{5}}{2} \approx 1.618034$.
    \item For the braid $[1,-2,1]$, the computed distance $d_R(p, \psi(p)) \approx 5.396091$ is significantly larger than $\mathrm{vol}(M_\psi) \approx 5.333489$, and the direction of the supremum ($61/17 \approx 3.588235$) is far from $\tau_+(\psi) = \sqrt{3} \approx 1.732051$. 
          This provides numerical evidence that the Teichm\"uller axis of $[1,-2,1]$ is not a geodesic with respect to $d_R$.
\end{itemize}

\subsection{braid[1,1,-2,-2]}
\begin{figure}[ht]
    \centering
    \begin{minipage}{0.48\textwidth}
        \centering
        \includegraphics[width=\textwidth]{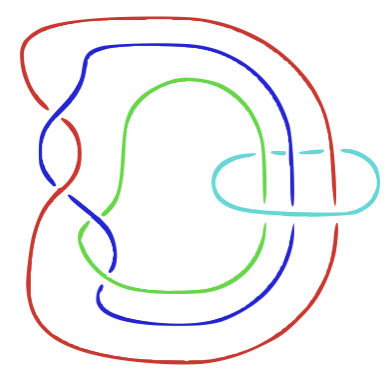}
    \end{minipage}
    \hfill
    \begin{minipage}{0.48\textwidth}
        \centering
        \includegraphics[width=\textwidth]{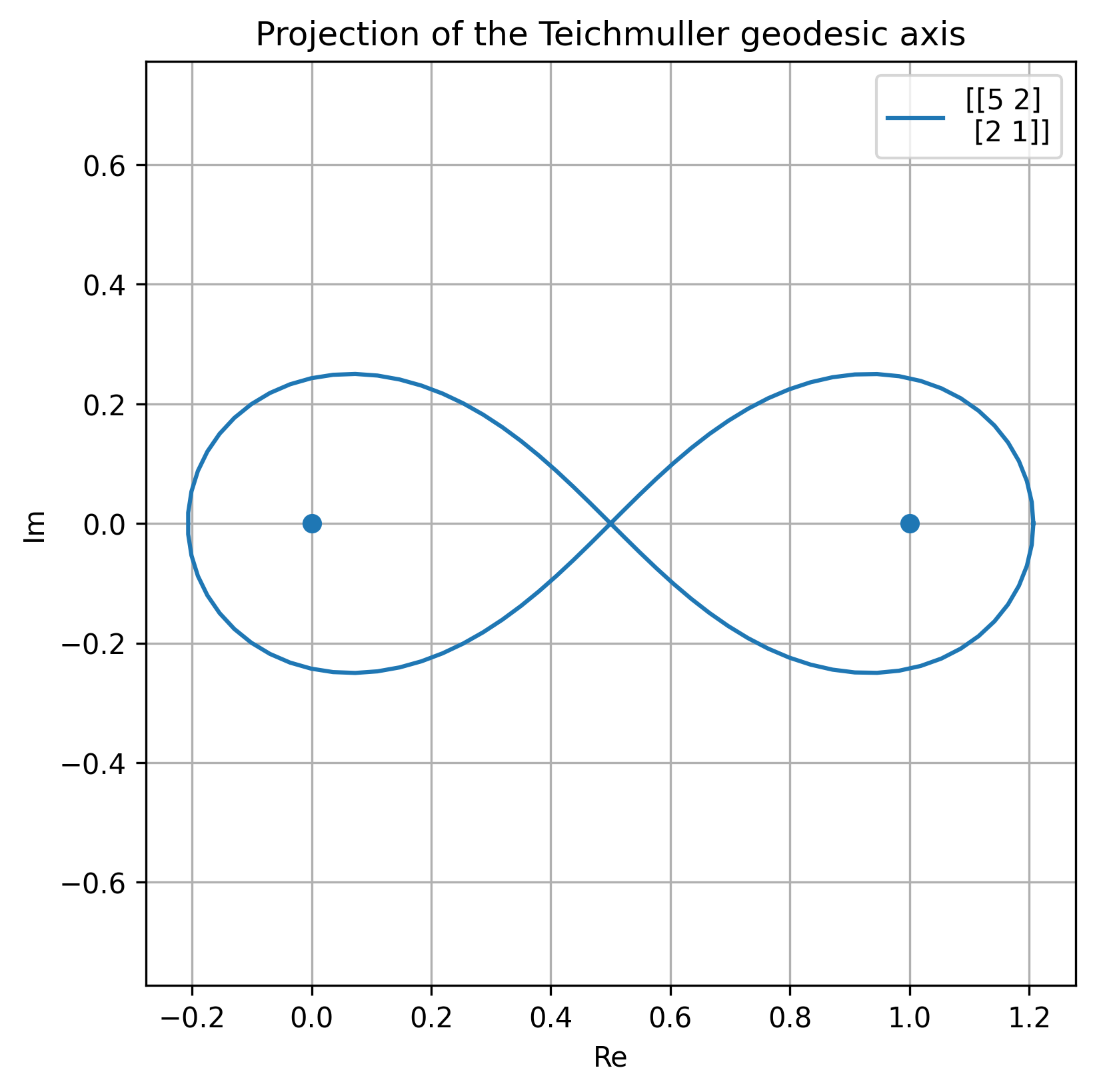}
    \end{minipage}
	\caption{The braid with word $[1,1,-2,-2]$ and the image of the Teichm\"uller geodesic axis in $\mathbb{C} \setminus \{0,1\}$.}
	\label{fig:1122}
\end{figure}

The fibered closure of the braid with word $[1,1,-2,-2]$ and the image of the Teichm\"uller geodesic axis in $\mathbb{C} \setminus \{0,1\}$ are depicted in Figure \ref{fig:1122}.
The complement of the fibered closure is known to have the smallest volume among the orientable cusped hyperbolic 3-manifolds with four cusps \cite{Yoshida}.

The braid with word $[1,1,-2,-2]$ corresponds to a pseudo-Anosov mapping class $\psi$ on the four-punctured sphere. 

The associated hyperbolic matrix $A$ is given by
\[
A = \begin{pmatrix} 5 & 2 \\ 2 & 1 \end{pmatrix}.
\]
The matrix $A$ has 
\begin{itemize}
	\item eigenvalues $\lambda_+ = 3 + 2\sqrt{2}$ and $\lambda_- = 3 - 2\sqrt{2}$,
	\item translation length $\ell_A = 2 \log(3 + 2\sqrt{2})$, and
	\item the invariant Teichm\"uller geodesic axis has endpoints at $\tau_+ = 1+\sqrt{2}$ and $\tau_- = 1-\sqrt{2}$ in the upper-half model of the Teichm\"uller space.
\end{itemize}

\subsection{braid[1,-2]}
\begin{figure}[ht]
    \centering
    \begin{minipage}{0.48\textwidth}
        \centering
        \includegraphics[width=\textwidth]{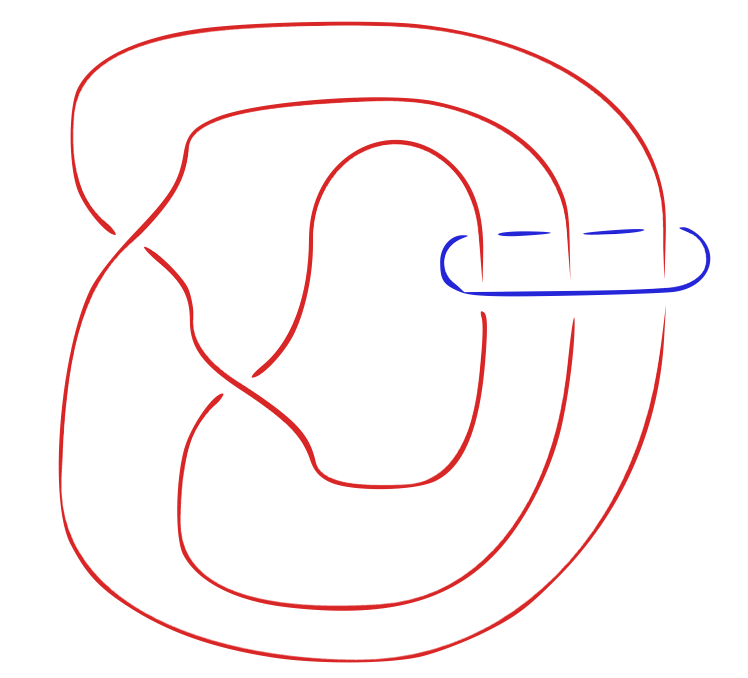}
    \end{minipage}
    \hfill
    \begin{minipage}{0.48\textwidth}
        \centering
        \includegraphics[width=\textwidth]{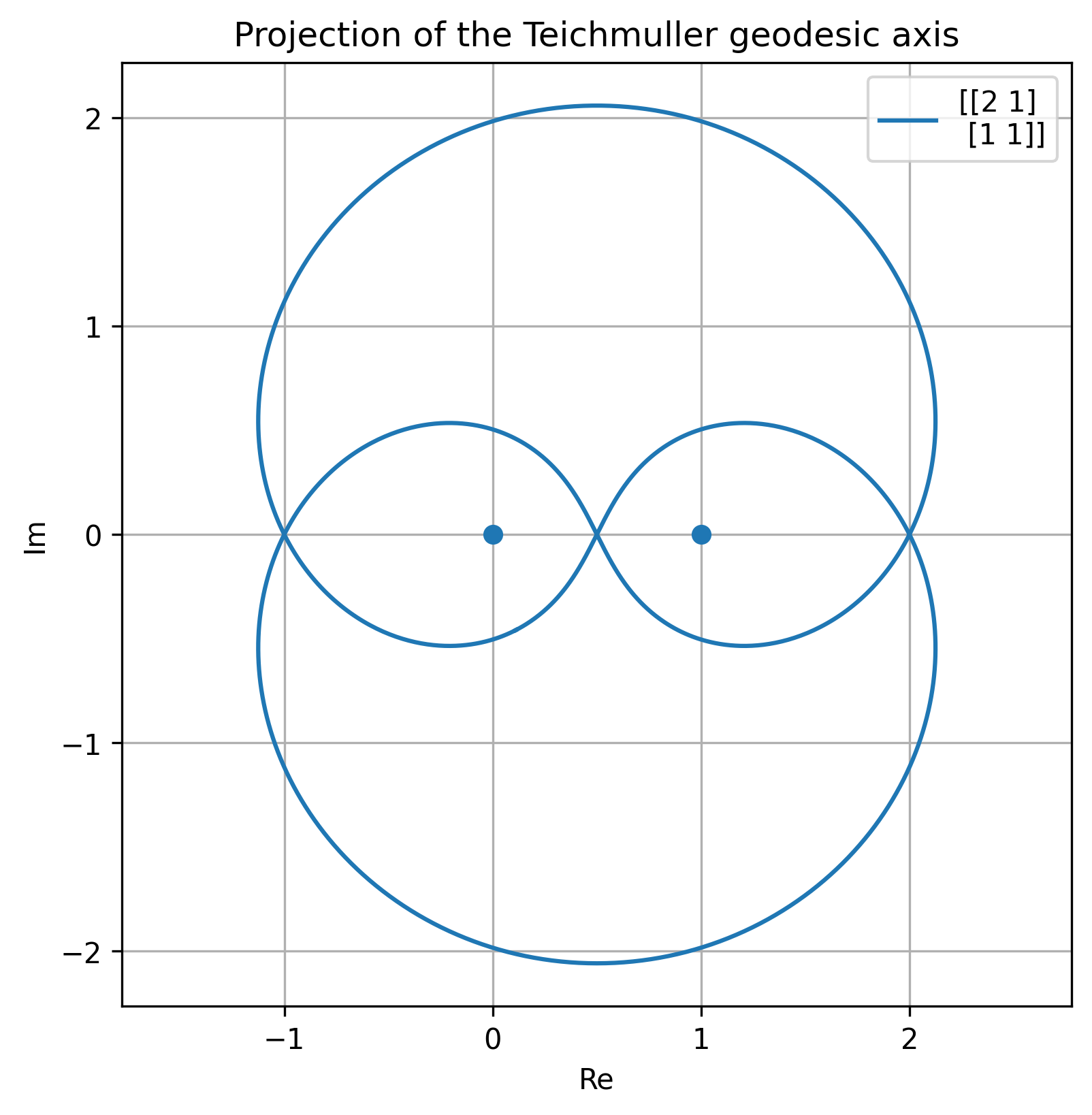}
    \end{minipage}
	\caption{The braid with word $[1,-2]$ and the image of the Teichm\"uller geodesic axis in $\mathbb{C} \setminus \{0,1\}$.}
	\label{fig:12}
\end{figure}

The fibered closure of the braid with word $[1,-2]$ and the image of the Teichm\"uller geodesic axis in $\mathbb{C} \setminus \{0,1\}$ are depicted in Figure \ref{fig:12}.
The braid $[1,-2]$ is known to have the smallest entropy among the $3$-braid pseudo-Anosov maps \cite{Matsuoka}.
The closure of the braid $[1,-2]$ is also known as the $6^2_2$ link.
The fibered closure of the braid $[1,-2]$ is homeomorphic to the $6^2_2$ link complement.

The associated hyperbolic matrix $A$ is given by
\[
A = \begin{pmatrix} 2 & 1 \\ 1 & 1 \end{pmatrix}.
\]
The matrix $A$ has 
\begin{itemize}
	\item eigenvalues $\lambda_+ = \frac{3 + \sqrt{5}}{2}$ and $\lambda_- = \frac{3 - \sqrt{5}}{2}$,
	\item translation length $\ell_A = 2 \log\left(\frac{3 + \sqrt{5}}{2}\right)$,
	\item and the invariant Teichm\"uller geodesic axis has endpoints at $\tau_+ = \frac{1 + \sqrt{5}}{2}$ and $\tau_- = \frac{1 - \sqrt{5}}{2}$ in the upper-half model of the Teichm\"uller space.
\end{itemize}

\subsection{braid[1,-2,1]}
\begin{figure}[ht]
    \centering
    \begin{minipage}{0.48\textwidth}
        \centering
        \includegraphics[width=\textwidth]{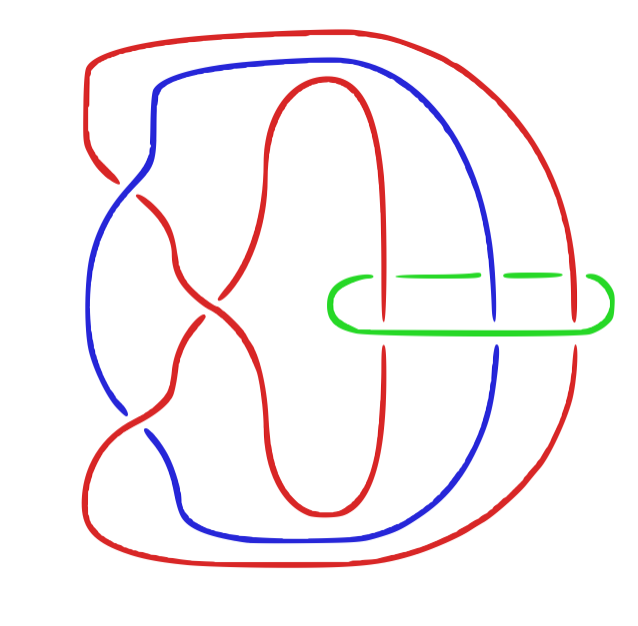}
    \end{minipage}
    \hfill
    \begin{minipage}{0.48\textwidth}
        \centering
        \includegraphics[width=\textwidth]{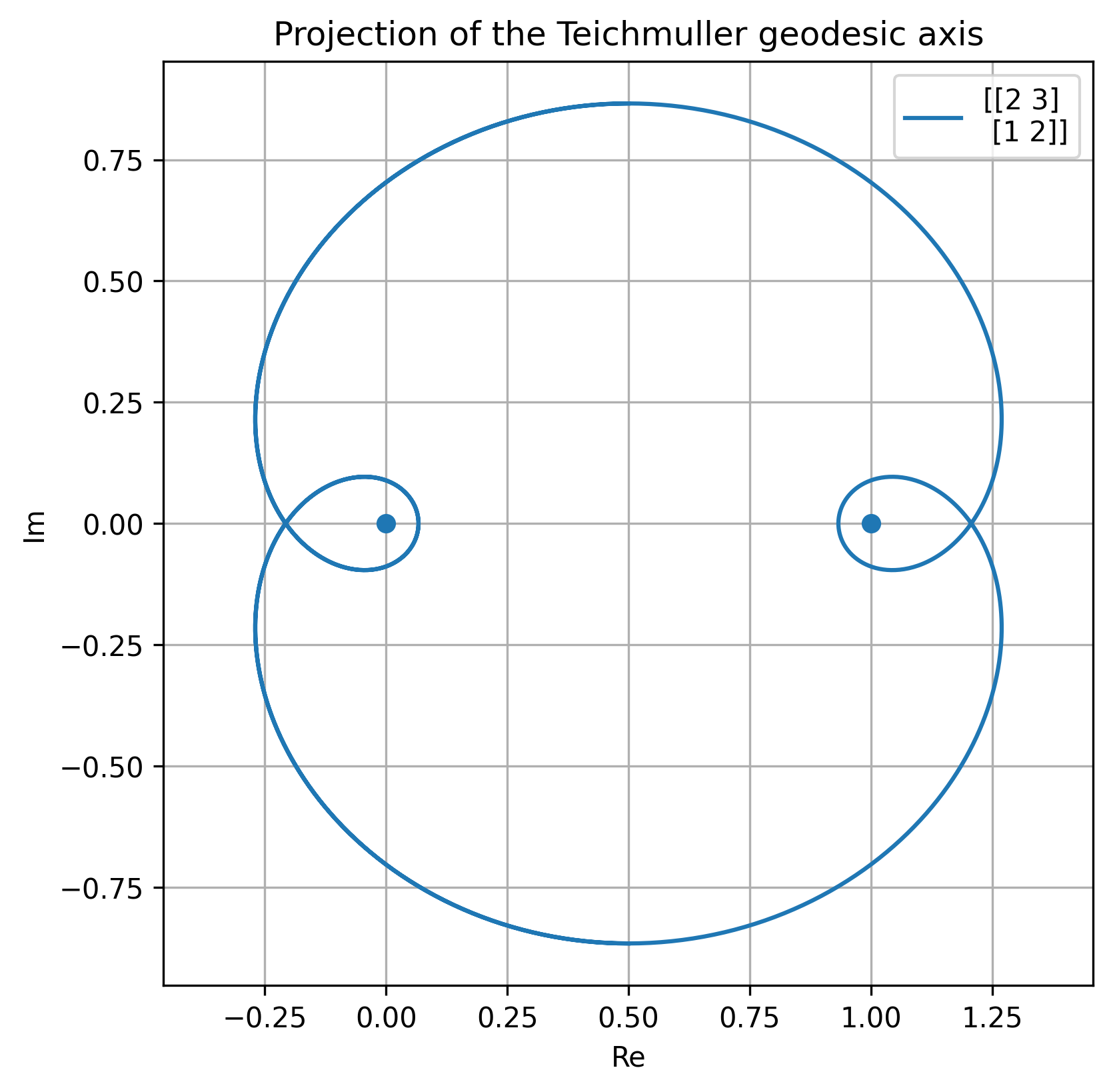}
    \end{minipage}
	\caption{The braid with word $[1,-2,1]$ and the image of the Teichm\"uller geodesic axis in $\mathbb{C} \setminus \{0,1\}$.}
	\label{fig:121}
\end{figure}

The fibered closure of the braid with word $[1,-2,1]$ and the image of the Teichm\"uller geodesic axis in $\mathbb{C} \setminus \{0,1\}$ are depicted in Figure \ref{fig:121}.

The complement of the fibered closure of the braid with word $[1,-2,1]$ is also known as the magic $3$-manifold.
See e.g. \cite{KKT-magic} for the discussion of entropy and volume arising from the fibration structures of the magic $3$-manifold.
The magic $3$-manifold is conjectured to have the smallest volume among the orientable cusped hyperbolic 3-manifolds with three cusps.
The associated hyperbolic matrix $A$ is given by
\[
A = \begin{pmatrix} 2 & 3 \\ 1 & 2 \end{pmatrix}.
\]
The matrix $A$ has 
\begin{itemize}
	\item eigenvalues $\lambda_+ = 2 + \sqrt{3}$ and $\lambda_- = 2 - \sqrt{3}$,
	\item translation length $\ell_A = 2 \log(2 + \sqrt{3})$,
	\item and the invariant Teichm\"uller geodesic axis has endpoints at $\tau_+ = \sqrt{3}$ and $\tau_- = -\sqrt{3}$ in the upper-half model of the Teichm\"uller space.
\end{itemize}

\section*{Tool Use}
During the preparation of this work, the authors used GitHub Copilot and ChatGPT for English proofreading, grammar checking, and improving the clarity of the exposition. ChatGPT was also used to assist in refining and optimizing the numerical computation code, primarily to improve execution speed. In addition, SnapPy \cite{SnapPy} and Python (including \texttt{scipy.optimize}) were used for the numerical experiments. All mathematical arguments, proofs, code, and numerical results were thoroughly reviewed and verified by the authors, who take full responsibility for the content of this paper.

\begingroup
\makeatletter
\let\@tocwrite\@gobbletwo
\makeatother
\section*{Acknowledgements}
We would like to thank Sadayoshi Kojima, Yohei Komori, Greg McShane, Makoto Sakuma, Toshiyuki Sugawa, Akitoshi Takayasu, and Yasushi Yamashita for helpful discussions and comments.


\endgroup

\end{document}